\documentclass[letterpaper]{article}

\usepackage{graphicx}
\usepackage[dvipsnames,svgnames,x11names]{xcolor}
\usepackage{tabularx}
\usepackage{array}
\usepackage{geometry}
\usepackage{appendix}
\usepackage{placeins}
\usepackage[colorlinks,linkcolor=DarkSlateBlue,citecolor=DarkSlateBlue,urlcolor=DarkSlateBlue]{hyperref}
\usepackage{amsmath,amssymb}
\usepackage{makecell}

\usepackage{booktabs}
\usepackage{microtype}

\usepackage{biblatex}
\iffalse
\else
\usepackage{crimson} 
\usepackage{gillius} 
\usepackage{cascadia-code} 
\usepackage[T1]{fontenc} 
\usepackage[baskervillef,vvarbb,upint]{newtxmath}
\usepackage[cal=boondoxo,bb=boondox,frak=boondox]{mathalfa}
\fi

\definecolor{titlegreen}{HTML}{1B5E3C}
\definecolor{titlegray}{HTML}{555555}
\definecolor{affilgray}{HTML}{333333}

\newcolumntype{b}{X}
\newcolumntype{s}{>{\hsize=.15\hsize}X}
\newcommand{\bA}{\mathbf{A}}
\newcommand{\bB}{\mathbf{B}}
\newcommand{\bD}{\mathbf{D}}
\newcommand{\bH}{\mathbf{H}}
\newcommand{\bM}{\mathbf{M}}
\newcommand{\bS}{\mathbf{S}}
\newcommand{\bX}{\mathbf{X}}
\newcommand{\bY}{\mathbf{Y}}
\newcommand{\bZ}{\mathbf{Z}}
\newcommand{\bR}{\mathbf{R}}
\newcommand{\bP}{\mathbf{P}}
\newcommand{\bLam}{\boldsymbol{\Lambda}}
\newcommand{\bDel}{\boldsymbol{\Delta}}

\newcommand{\authoraffil}[2]{%
  \textbf{#1}, {\emph {#2}} \\
}

\begin{document}

\newgeometry{
    top=0.65in,
    bottom=0.65in,
    left=0.9in,
    right=0.9in
}

\begin{titlepage}
    \thispagestyle{empty}
    \centering

    {\small\color{titlegray}\MakeUppercase{Technical Report}\par}
    
    \vspace{0.6cm}

    \begin{minipage}{0.92\textwidth}
        \centering
        {\LARGE\bfseries\color{titlegreen}
            A Montage of Mixed Precision Methods\par}
    \end{minipage}

    \vspace{0.4cm}

    {\color{titlegreen}\rule{0.72\textwidth}{1.2pt}\par}

    \vspace{1cm}

    {\large\bfseries Authors\par}
    \vspace{0.35cm}

    \begin{tabular}{@{}c@{\hspace{2.5em}}c@{}}
        Harun Bayraktar\textsuperscript{6}
            & Akash Dhruv\textsuperscript{1, c} \\[2pt]
        Al Geist\textsuperscript{7, b}
            & Jens Glaser\textsuperscript{7, b}  \\[2pt]
        Hatem Ltaief\textsuperscript{4}
            & Piotr Luszczek\textsuperscript{3, 5, a} \\ [2pt]
        Phani Motamarri\textsuperscript{2} 
            & Katsuhisa Ozaki\textsuperscript{8} \\[2pt]
    
    \end{tabular}

    \vspace{1cm}

    {\large\bfseries Editors\par}
    \vspace{0.35cm}

    \begin{tabular}{@{}c@{\hspace{2em}}c@{\hspace{2em}}c@{\hspace{2em}}c@{\hspace{2em}}c@{\hspace{2em}}c@{}}
        Aditya Kashi\textsuperscript{7, b}
        & Paul Lin\textsuperscript{6}
        & Hao Lu\textsuperscript{7, b}
        & Piotr Luszczek\textsuperscript{3, 5, a}
        & Feiyi Wang\textsuperscript{7, b}
    \end{tabular}
    
    \vspace{2cm}

    \begin{minipage}{0.92\textwidth}
        \normalsize
        \color{affilgray}
        \renewcommand{\arraystretch}{1.1}
    \begin{tabularx}{\textwidth}{
        @{}>{\centering\arraybackslash}X@{}
        }
        \textsuperscript{1}
        Argonne National Laboratory, USA \\

        \textsuperscript{2}
        Indian Institute of Science, India \\

        \textsuperscript{3}
        Innovative Computing Laboratory, University of Tennessee, Knoxville, USA \\

        \textsuperscript{4}
        King Abdullah University of Science and Technology, Saudi Arabia \\

        \textsuperscript{5}
        MIT Lincoln Laboratory, USA \\

        \textsuperscript{6}
        NVIDIA, USA \\

        \textsuperscript{7}
        Oak Ridge National Laboratory, USA \\

        \textsuperscript{8}
        Shibaura Institute of Technology, Japan \\
    \end{tabularx}
    \end{minipage}

    \vfill
    
    {\normalsize December 2026\par}

    \vspace{2cm}

    {\color{titlegreen}\rule{0.72\textwidth}{0.6pt}\par}

    \vspace{0.35cm}

    \begin{tabular}{lr}
        \makecell[c]{Oak Ridge National Laboratory is managed by UT-Battelle LLC \\ for the US Department of Energy}
        & \raisebox{-0.5\height}{\includegraphics[width=4cm]{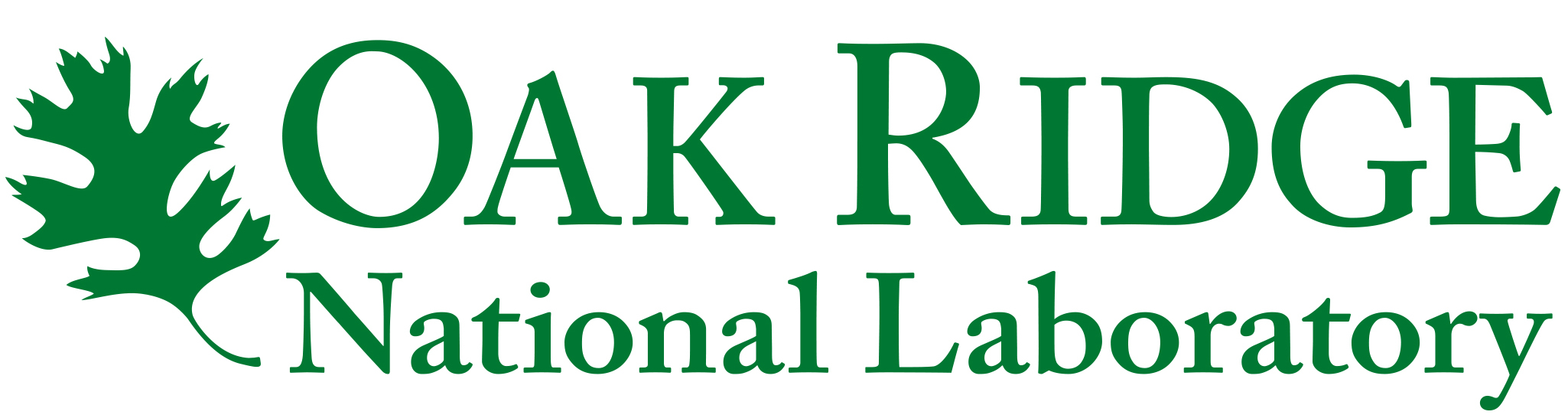}} \\
    \end{tabular}
        \vspace{0.2cm}

\end{titlepage}

\restoregeometry

{
  \centering\small


  %
  %
  %



\fbox{\parbox{4in}{
This report was prepared as an account of work sponsored by an agency of the
United States Government. Neither the United States Government nor any agency
thereof, nor any of their employees, makes any warranty, express or implied, or
assumes any legal liability or responsibility for the accuracy, completeness, or
usefulness of any information, apparatus, product, or process disclosed, or
represents that its use would not infringe privately owned rights. Reference
herein to any specific commercial product, process, or service by trade name,
trademark, manufacturer, or otherwise, does not necessarily constitute or imply
its endorsement, recommendation, or favoring by the United States Government or
any agency thereof. The views and opinions of authors expressed herein do not
necessarily state or reflect those of the United States Government or any agency
thereof.}}

    \vspace{1cm}

    \fbox{\parbox{5in}{
    \textsuperscript{a}%
    {Research was sponsored by the Department of the Air Force Artificial Intelligence Accelerator and was accomplished under Cooperative Agreement Number FA8750-19-2-1000  The views and conclusions contained in this document are those of the authors and should not be interpreted as representing the official policies, either expressed or implied, of the Department of the Air Force or the U.S.\ Government. The U.S.\ Government is authorized to reproduce and distribute reprints for Government purposes notwithstanding any copyright notation herein.}
    \vspace{0.2cm}

    \textsuperscript{b}%
    {This research used resources of the Oak Ridge Leadership Computing Facility at the Oak Ridge National Laboratory, which is supported by the Advanced Scientific Computing Research programs in the Office of Science of the U.S. Department of Energy under Contract No. DE-AC05-00OR22725.}
    \vspace{0.2cm}

    \textsuperscript{c}%
    {Research is supported by UChicago, LLC, under Contract No. DE-AC02-06CH11357 with the U.S. Department of Energy, Office of Science.}

    }}

}

\clearpage

\tableofcontents

\section{Introduction}

New and upcoming high performance computing (HPC) platforms are incorporating
disproportionately large capacity for low-precision arithmetic, while their
double-precision (64 bit floating-point) throughput is increasing slowly,
plateauing, or even decreasing. This is largely driven by the needs and
advances of artificial intelligence (AI) model training and inference, mostly
by the largest hardware/software companies (hyperscalers or neoclouds).
Meanwhile, the resource needs of computational science continue to rise
unabated due to the increases in simulated model sizes and resolution.
For many scientific domains, the high levels of low-precision compute
throughput on modern hardware is not directly usable because of accuracy or
stability requirements of first-principles simulations. There are also several
types of data-driven methods in scientific studies that do not use neural
networks nor gradient descent, and thus do not automatically benefit from
low-precision compute throughput. Furthermore, a majority of scientific
applications running at HPC centers and supercomputing sites are not
compute-limited but rather constrained by memory
bandwidth~\cite{austin2024roofline,cankur2025characterizing,antici2024mcbound}.
Can low-precision formats meaningfully accelerate such applications? With this
question, we open a debate of great interest with an eventual goal to formulate
guidelines for computational scientists in different domains how they should
utilize low-precision capabilities of modern hardware, while understanding
the impact on applications' accuracy. This is crucially important for metrics
essential for scalable science: time to solution, storage footprint, and energy
efficiency. Their relevance cannot be overstated for scientific software and
its productivity while running costs of HPC facilities.

The Mixed- and Adaptive-Precision Methods for Science (MxP4S) workshop
series serves as a forum to make connections between computational
science researchers in various application domains, numerical analysts,
and computer scientists.  We expect these meetings to inform the domain
scientists of the capabilities of mixed-precision algorithms, while
challenging numerical algorithm developers to provide solutions that
address the needs of the various scientific domains. Such discussions
around mixed-precision methods for scientific computing are also
expected to be of high value to hardware vendors, system integrators,
and HPC facility stewards to guide the development and procurement of
HPC infrastructure for scientific computing.

The first iteration of the workshop was a non-archival event with a
half-day span. There were seven invited talks of 18 minutes each,
followed by a panel discussion. This report serves as a summary of the
proceedings of the workshop and paints a picture of 
mixed-precision that emerged from it as clear outcomes.

\section{Executive summary}

Choices taken in computer hardware design are increasingly driven by the
needs of Artificial Intelligence~(AI) and its two main operating modes:
model training and inference.  In particular, this means that the
overwhelming area of a computing chip is now disproportionately
dedicated to handling low-precision number formats suitable for machine
learning models of AI.  However, as such these low-precision formats are
not adequate for scientific computing, which requires at least some
operations to be performed in higher precision formats such as the
IEEE~754 double precision (FP64) format~\cite{ieee754-2019} due to its
extended accuracy, range or both.
In response to this trend, computational scientists are
developing mixed-, emulated- and adaptive-precision numerical algorithms
that can tolerate the use of low-precision formats for many of their
operations, while still delivering a solution of adequate accuracy for
data from science and engineering disciplines.  The aim is that on
modern hardware exclusively targeting AI processing, these new methods
utilize less time and energy per useful solution than classical methods
that utilize high precision for all operations.

Several general methodologies have been proposed by the community so far
to deal with this upheaval of accuracy-performance-energy balance. Dense
matrix-matrix multiplication (`GEMM') is a key motif in
few key scientific applications such as high-order discretizations or
electronic structure calculations. GEMM emulation has been proposed as
an efficient technique that delivers GEMM with adjustable accuracy and
performance profiles. The weaknesses of this approach are being
addressed via innovations by academia and industry.
These include automatic determination of a key parameter, reducing the memory footprint, and extension to operations other than GEMM.
Next, large dense systems of linear equations typically written as
$\boldsymbol{Ax} = \boldsymbol{b}$ are another important motif in applications.
Adaptive precision linear solvers that automatically choose the precision of a
matrix tile based on its norm is an approach to leverage low-precision
units for this task. Microscaling for low-precision formats has
been used in dense Cholesky factorization to solve symmetric positive
definite linear systems.
An innovative new approach known as a residual-based formulation has been proposed for the nonlinear Hermitian
eigenvalue problems. This method enables one to use lower-precision
formats for some time-consuming internal steps within each nonlinear
iteration.

However, there exist scientific programs which have significant parts
that do not fall into one of these common motifs. AI-assisted workflows
coupled with precision analysis tools can be a promising methodology to
discover different parts of any given application code that can tolerate
the use of low-precision formats.

These methods have been applied to various scientific fields including tomographic reconstruction in space observation, geostatistics, material science using Density Functional Theory (DFT) and multiphase fluid flow.

While the community is moving forward with many innovative ideas, there are still challenges to be addressed before low-precision can be utilized in diverse scientific applications.
One challenge is that most low-precision formats and operations are not
standardized and can vary across hardware vendors and generations. In
particular, non-standard subnormal handling in low-precision units can
introduce challenges in making mixed-precision codes universally
robust and fast.
Another issue, particularly with GEMM emulation discussed above,
is that the community is still grappling with how to evaluate robustness and suitability for an application. In this regard, there have been efforts to construct matrix patterns that can stress-test a given implementation.
A third issue is that scientific applications spend a majority of their time running subroutines whose performance tends to be limited by memory bandwidth rather than floating point compute throughput. It is not clear how one might achieve both accuracy and performance in such subroutines if the FP64 throughput of processors falls below what is needed to saturate the memory bandwidth.
This also illustrates how some of these considerations depend on hardware vendors' development roadmaps.
There are other areas where more research and development is needed.
These include memory efficiency, multi-faceted benchmarking, and software tooling
development.

\clearpage

\section{Do we need FP64 for supercomputing?}
\authoraffil{Al Geist}{Oak Ridge National Laboratory, USA}

AI hardware vendors increasingly drive future processor features, while
HPC no longer drives chip design to the same extent. As a result,
support for FP64 is decreasing in performance or altogether absent on
some modern chips.  Performance is increasingly focused on very
low-precision formats such as FP8 and FP4 and on specialized inference
integrated circuits. This raises a key question, ``What can the HPC
community do if FP64 support becomes scarce or disappears?"

There are three fundamental needs for FP64 in supercomputing due to the
basic properties of computer science, mathematics, and science. First,
from a computer-science perspective, floating-point numbers approximate
real numbers, so each operation introduces a small roundoff error.
Across large and long-running calculations, errors can accumulate and
lead to an incorrect result. Second, from a mathematical perspective,
algorithms can be sensitive to perturbations and to how accurately a
solution is represented. Insufficient precision can prevent convergence,
cause divergence, or produce convergence to the wrong answer. Third,
from a scientific-representation perspective, problems may involve
values spanning very large ranges and may require calculating small
differences between two values. Common science problems where this is
the case include materials, catalysts, and biology, where small
differences in energy levels matter to the solution, and where energy
ranges can span more than nine orders of magnitude. These fundamental
needs argue specifically for high-precision but not necessarily FP64.
The community of supercomputer users have found that FP32 is
insufficient and that in all be a few science cases FP64 is more than
adequate to achieve a correct result.

Although FP64 may be needed to get the correct result, it is also true that FP64 may not be necessary for all calculations. Mixed-precision approaches are becoming very popular in supercomputing. One approach is to use lower precision to obtain an initial solution and then apply iterative refinement. This requires a problem suitable for an iterative method, such as Newton’s method; the low-precision result must be close enough to the true solution for refinement to converge; and the problem’s condition number must be sufficiently small. Otherwise, refinement can fail.
A second approach is to use lower precision in portions of a calculation where gradients are small, while retaining FP64 elsewhere. This is similar to adaptive mesh refinement, except that the adaptation is in numerical precision rather than spatial resolution. It requires identifying, possibly dynamically, where gradients are small, and adaptive algorithms that are able to tolerate boundaries between regions using different precisions, including boundaries that may move as the simulation evolves.

What if future accelerator chips don't support FP64 at all? If this happens, users will have a few options. The first is software-based higher precision, in which multiple lower-precision words represent a higher-precision number. This technique has existed since the 1960s and is used in some problems requiring 128-bit arithmetic, but has often been avoided because it can be two to three orders of magnitude slower than hardware-based FP64.
The second is the Ozaki
method~\cite{ozaki2012,ootomo2024,Ozaki2026SchemeII,Uchino2025GEMMul8}
(described later in this paper) which
emulates FP64 using lower-precision hardware in an accelerator such as a
GPU. This is much faster than software-based higher precision, but
consumes additional memory, potentially reducing the science problems
that can be solved. Its advantage is variable precision, for example,
54-bit precision of FP64 can be replaced with 48-bit precision. So
applications can use only what they need. The main drawback of the Ozaki
method is that it is limited to matrix multiplication. Recent studies on
the Frontier exascale computer has shown that over 95\% of all FP64
operations on science problems are not matrix multiplication.  They are
Level~1 and Level~2 BLAS operations where Ozaki is not effective.  The
third is to use CPU-based FP64.  Historically, this has been about
10-times slower than GPU-based FP64, but the recent success of the
Lineshine all-CPU supercomputer at the top of the TOP500 list, shows
that CPU-based FP64 is still a viable option for users.

At the system level, the goal is to sustain general, adaptable scientific computing beyond exascale in a hardware environment increasingly shaped by AI workloads. If FP64 availability becomes limited, the HPC community needs to determine where FP64 is essential and where lower precision can be used safely while preserving scientific accuracy as chip-design priorities change. Mixed-precision algorithms, AI-assisted application analysis, and higher-precision emulation are possible adaptation strategies.

\section{Dispelling many of the perceived challenges in adopting the Ozaki scheme in scientific computing}
\authoraffil{Harun Bayraktar}{NVIDIA, USA}
\label{sec:bayraktar}

\subsection{Motivation}

The peak throughput of the reduced precision matrix multiply-accumulate (MMA) units on GPU tensor cores 
has grown much faster than that of the FP64 MMA (DMMA) units. On the NVIDIA GB200, the 
INT8 MMA (IMMA) units have two orders of magnitude higher throughput than the DMMA units. This 
ratio motivates methods such as the Ozaki schemes~\cite{ozaki2012,ootomo2024,Ozaki2026SchemeII}, 
which perform an FP64 matrix multiply (DGEMM) as a set of low-precision matrix multiplies on the tensor 
cores. As an example of the resulting benefit, the cuBLAS implementation of Ozaki~Scheme~II reaches 
approximately 150~TFLOP/s for DGEMM on GB200 with 16 moduli, delivering a 3.5$\times$ speedup over native FP64.

Productizing the Ozaki schemes in the cuBLAS library~\cite{cublasdocs,cublasblog} requires
more than fast kernels. The library must guarantee FP64-level accuracy for arbitrary inputs
without user intervention. We described the algorithms that provide this guarantee in our
SCA/HPC~Asia 2026 paper~\cite{schwarz2026ozaki}: the Exponent Span Capacity (ESC) algorithm, which
analyzes the exponent range of the inputs, and the Automatic Dynamic Precision (ADP) algorithm,
which uses the ESC result to select the number of slices or moduli, or to fall back to the native
FP64 kernel when emulation is not beneficial. ADP also handles non-numbers (NaN) and 
infinities (Inf) in the inputs.

In the past couple of years we have collected the concerns that computational scientists raise most often
when they consider adopting emulation. The five most common ones are:
\begin{enumerate}
\item Emulation does not work for my problem because too many slices or moduli are needed.
\item The results are not as accurate as IEEE FP64.
\item Emulation uses too much memory.
\item Emulation does not deliver performance for non-square matrices.
\item Emulation does not deliver performance for small matrices.
\end{enumerate}
In this contribution, we summarize the evidence we presented at the
workshop for each concern above. The results
were gathered on NVIDIA B200 and GB200 GPUs with public and internal cuBLAS releases available in
May 2026. Recent cuBLAS releases have shipped some of the functionality described below since the workshop, 
and the results may differ in those releases.

\subsection{Number of moduli and the Exponent Span Capacity algorithm}

The cost of Ozaki~Scheme~II grows linearly with the number of moduli, and the number of moduli
required depends on the input data~\cite{schwarz2026ozaki}. Therefore the performance depends on the input
data, and depending on the GPU throughput specifications, a fallback to native FP64 may occur
for problems that would otherwise run slower with the Ozaki schemes.

\begin{figure}[t]
\centering
\includegraphics[width=0.85\linewidth]{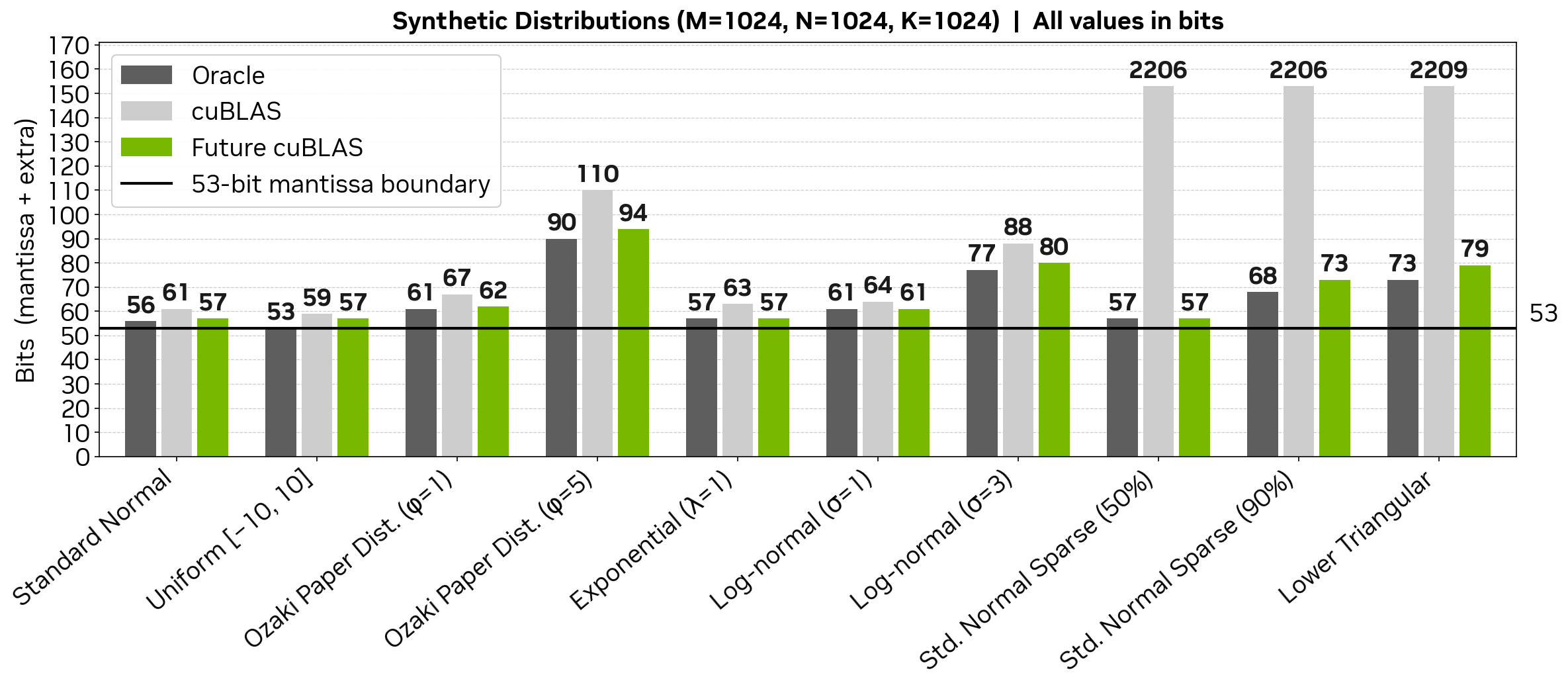}
\caption{Number of mantissa bits selected by an oracle, by the current cuBLAS ESC algorithm, and
by the new ESC algorithm for ten synthetic input distributions ($M=N=K=1024$).}
\label{fig:bayraktar-esc}
\end{figure}

The number of moduli needed for FP64-level accuracy is chosen by ADP, based on the ESC analysis of
the inputs. The ESC algorithm in the current cuBLAS release guarantees the accuracy, however its bound is loose
and it selects too many bits for some inputs, which leads to poor speedups or unnecessary fallback to
native FP64. Figure~\ref{fig:bayraktar-esc} compares, for ten synthetic input distributions at $M=N=K=1024$,
the number of mantissa bits selected by an oracle (an $O(N^3)$ computation), by the current cuBLAS ESC~\cite{schwarz2026ozaki}, and by a new ESC
algorithm that is still conservative but has a tighter bound. The new ESC algorithm is within a few
bits of the oracle. We plan to productize the new ESC algorithm in cuBLAS by the end of 2026 and to
publish the algorithm when it is ready, as we did for the current version~\cite{schwarz2026ozaki}.

\subsection{Accuracy relative to IEEE FP64}

Two separate questions are often combined under this concern: whether emulation follows IEEE~754
semantics for special values, and whether the results are as accurate as native FP64.

We note that IEEE~754-2019 defines dot products and other reductions only as
implementation-defined approximations whose results and exceptional behavior may differ between
implementations (Section~9.4 of~\cite{ieee754-2019}), and native BLAS library implementations
of operations involving reductions, such as GEMM, also differ from each other in these cases.

As regards special values, the current cuBLAS emulation detects NaN and Inf in the input matrices and
falls back to the native FP64 kernel. Because the Ozaki schemes work with fixed-point integer arithmetic,
they can return a different exception or no exception, since the integer arithmetic can recover from
cases that raise an exception in FP64. This is consistent with the IEEE~754 standard, as a different
order of operations can also return different results and exceptions.

Recently, in order to measure the accuracy of the results, Demmel et al.~\cite{demmel2026grading}
proposed grading BLAS implementations by their error bounds rather than by scalar IEEE~754 semantics,
and they note that libraries with ADP pass such tests with grade A.

\begin{figure}[t]
\centering
\includegraphics[width=0.495\linewidth]{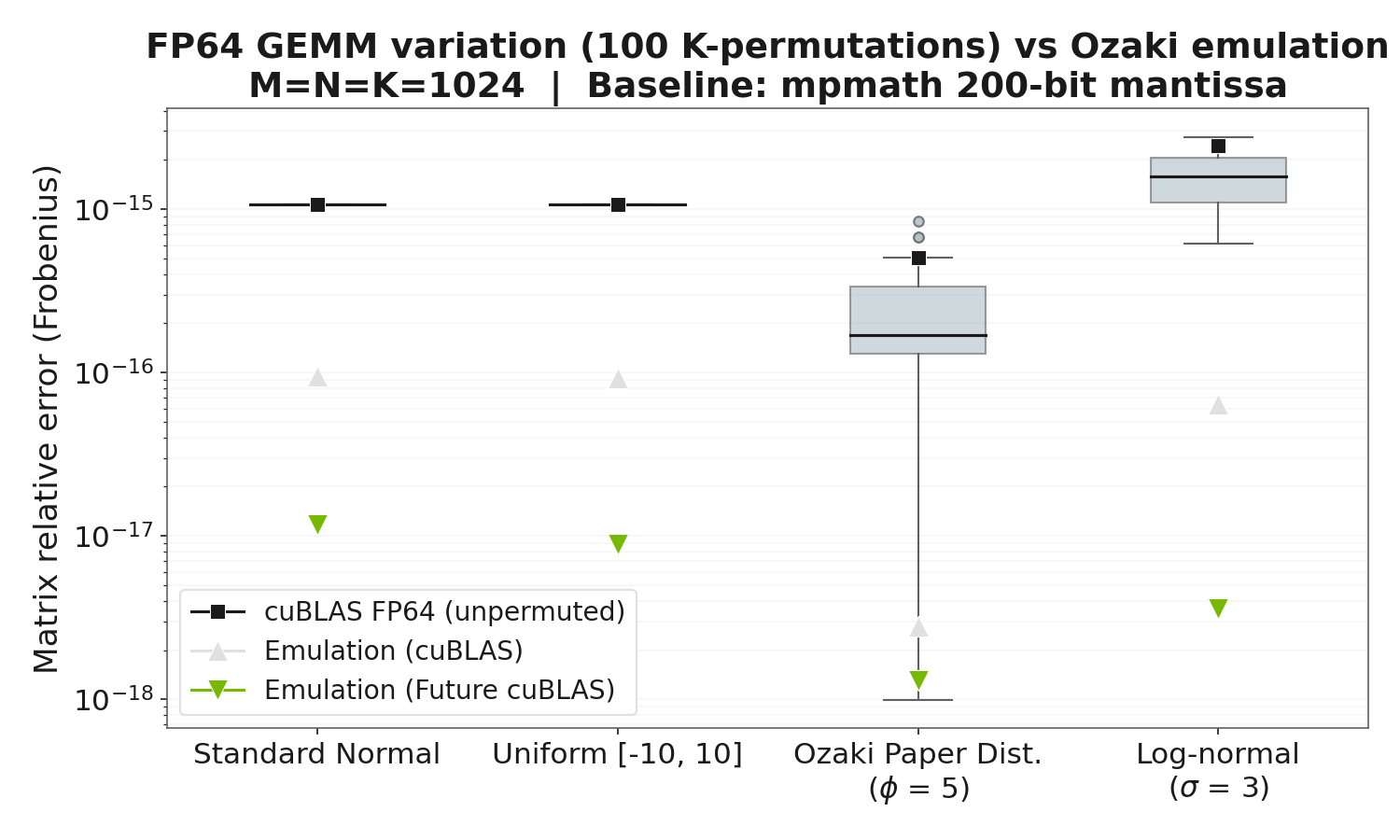}\hfill
\includegraphics[width=0.495\linewidth]{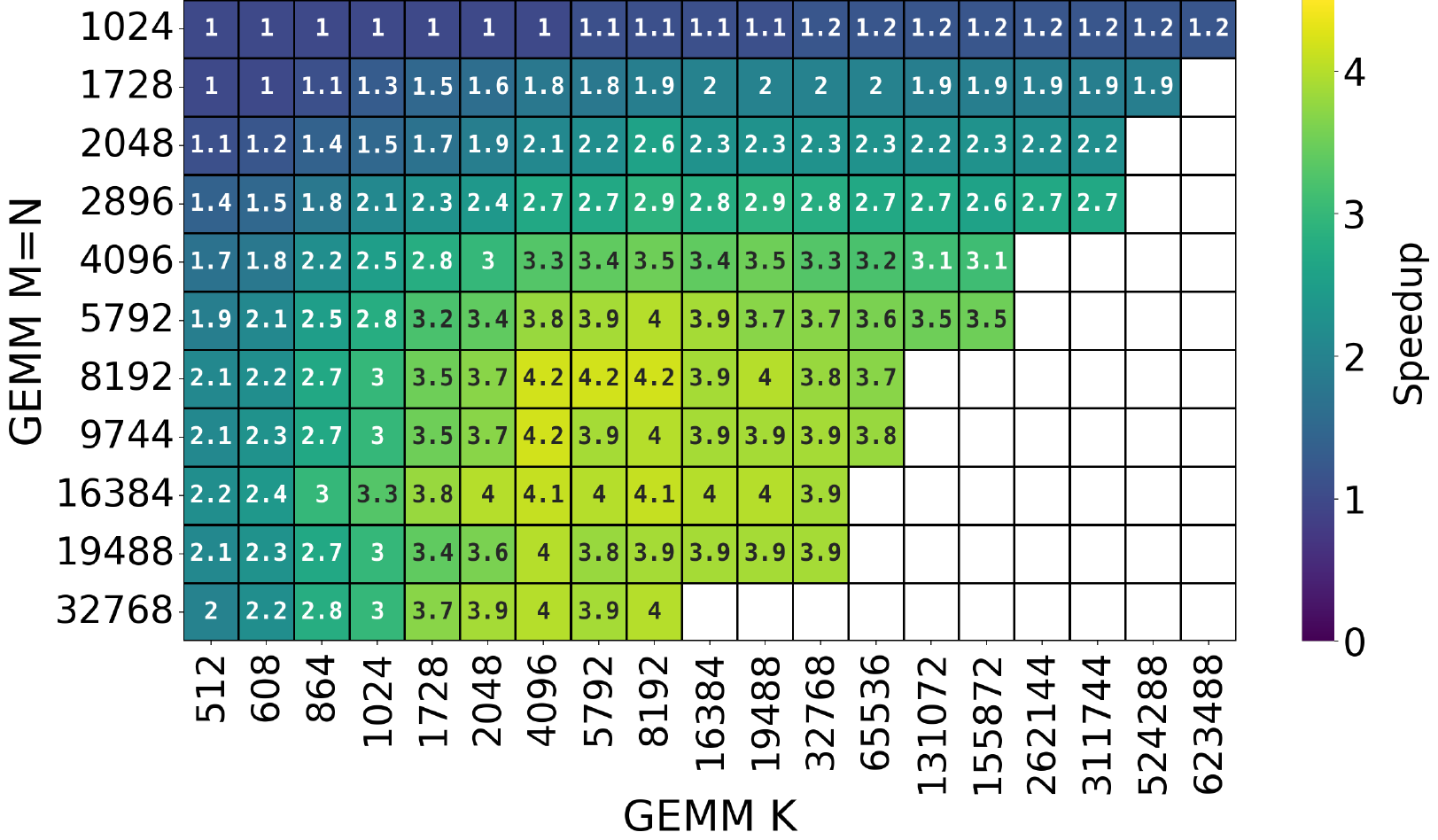}
\caption{Left: relative Frobenius error of native cuBLAS FP64 DGEMM over 100 permutations of the
$K$ dimension (box plots), of the current cuBLAS ESC with Ozaki~Scheme~I, and of the new ESC
algorithm with Ozaki~Scheme~I, for four input distributions at $M=N=K=1024$, against a 200-bit mpmath reference.
Right: speedup of Ozaki~Scheme~II DGEMM over native FP64 DGEMM on GB200 as a function of $M=N$
(rows) and $K$ (columns). Ozaki~Scheme~II is planned for cuBLAS by the end of 2026.}
\label{fig:bayraktar-results}
\end{figure}

Turning our attention to accuracy, Figure~\ref{fig:bayraktar-results} (left) compares the relative Frobenius error of
the emulated DGEMM with the spread of native FP64 results obtained by permuting the $K$ dimension
100 times, against a 200-bit mpmath reference, for four input distributions at $M=N=K=1024$. The
emulated results with the new ESC algorithm are FP64-level accurate, and in these cases more
accurate than native FP64, because the slice products are accumulated exactly.

\subsection{Memory footprint}

The Ozaki schemes store the sliced or modular representation of the inputs, and the workspace can reach
twice the size of the FP64 inputs, which reduces the size of the largest problem that fits in GPU memory. To reduce
the memory required, we added a limited memory policy to cuBLAS, which blocks the computation so that the
workspace stays within a user-set budget. We measured the impact of this on DGEMM throughput on B200 with an 8~GB
workspace budget relative to unlimited workspace, for $M=N$ from 512 to 32768 and $K$ from 1024 to
155872. The ratio ranges from 91\% to 111\%. The cases above 100\% come from the new blocking
strategy, which also changes the order in which blocks of the computation complete, and this order
leads to a performance uplift of up to 11\% for the largest $K$. The limited memory policy was
released with CUDA Toolkit 13.3 (cuBLAS 13.5.1.27).

\subsection{Non-square matrices}

It is worth noting that the fixed overheads of slicing and reconstruction weigh more on matrices where one dimension is
small, and such shapes can be memory bound rather than compute bound. However, it is not true that the Ozaki schemes
can only deliver performance gains for square matrices. Figure~\ref{fig:bayraktar-results} (right) shows the speedup of Ozaki~Scheme~II over native FP64
on GB200 for $M=N$ from 1024 to 32768 and $K$ from 512 to 623488. The speedup exceeds 2$\times$
for $M=N\geq 2896$ and $K\geq 1024$, and reaches 4.0$\times$ to 4.2$\times$ for $M=N\geq 5792$ and
$K\geq 2048$. Upcoming cuBLAS releases will continue to improve all aspect ratios.

\subsection{Small matrices}

For small matrices, the per-call overheads of slicing, reconstruction, and the ESC analysis
dominate, and emulation does not deliver a speedup today. We consider this the one open challenge
of the five identified earlier. Addressing it likely requires new
application programming interfaces (APIs), for
example batched or grouped interfaces that amortize the input analysis and the conversion across
many small products, rather than improvements to the existing single-GEMM path.

\subsection{Summary and wider implications}

Of the five perceived challenges with the Ozaki schemes, four are addressed by work that is either released or planned
for release in 2026: the new ESC algorithm reduces the number of moduli for difficult input matrices, the 
results are FP64-level accurate and in some of the measured cases more accurate than native FP64,
the limited memory policy bounds the workspace without a loss in throughput, and Ozaki~Scheme~II
delivers 2$\times$ to 4.2$\times$ speedups across a wide range of non-square shapes. Delivering speedups on small
matrices remains open and likely requires new APIs.

These improvements carry over to applications. One example is from computational quantum chemistry.
For the density-fitted exchange (DF-K) build in the cuEST library for a 300-atom benzene cluster at the
HF/def2-SVP level on B200, the current cuBLAS Ozaki~Scheme~I with ESC runs at 0.9$\times$ the
native FP64 speed, cuBLAS Ozaki~Scheme~II with the new ESC runs 1.3$\times$ faster than native
FP64, and Ozaki~Scheme~II at a fixed 48 mantissa bits (selected by the application from its own
accuracy requirement) runs 2.1$\times$ faster, with the error in the orbital gradient unchanged at
approximately $2\times10^{-13}$. The wider implication for scientific computing is that FP64-level
matrix multiplication for all but small problems no longer depends on the FP64 throughput of the hardware. As the gap between
low-precision tensor core throughput and native FP64 throughput widens with each GPU generation,
libraries that productize the Ozaki scheme with automatic accuracy control make this throughput
available to existing applications without changes to their numerical methods.

\section{Ozaki schemes and applications to numerical linear algebra: Benchmark results beyond GEMM}
\authoraffil{Katsuhisa Ozaki}{Shibaura Institute of Technology, Japan}




We presented at the workshop performance results for Ozaki Scheme
II~\cite{Ozaki2026SchemeII}, which emulates high-precision
matrix multiplication using low-precision arithmetic.
Table~\ref{tab:gemmul8-accmode-gflops} reports the performance
(in GFLOPS) achieved using GEMMul8~\cite{Uchino2025GEMMul8},
developed by Uchino, while
Table~\ref{tab:nvidia-eager55-gflops} presents the corresponding
results obtained using the CUDA libraries.

The experiments were conducted on an NVIDIA GeForce RTX 5060 Ti
GPU with 16 GB of device memory using CUDA Toolkit 13.4
(\texttt{nvcc} 13.4.59), cuBLAS 13.7.0, cuSOLVER 12.3.2,
and GEMMul8 v3.5.3 (commit \texttt{ce63fe9}).
GEMMul8 was run in \texttt{accmode} using the INT8 backend
with 14 moduli.
For the NVIDIA library benchmarks, FP64 emulation was configured
to use the Eager strategy with the emulation mantissa bit count
fixed at 55.

\begin{table}[htbp]
  \centering
  \caption{Performance of GEMMul8 in \texttt{accmode} using
    the INT8 backend with 14 moduli on an NVIDIA GeForce
    RTX 5060 Ti. All values are in GFLOPS.}
  \label{tab:gemmul8-accmode-gflops}

  \small
  \renewcommand{\arraystretch}{1.1}
  \begin{tabular*}{\linewidth}{@{\extracolsep{\fill}}lrrrrr@{}}
    \\
    \toprule
    BLAS Routine & \multicolumn{5}{c}{Matrix order: $N$} \\
    \cline{2-6}
     & 1,024 & 2,048 & 4,096 & 8,192 & 16,384 \\
    \midrule
    DGEMM   & 3,609 & 4,950 & 7,064 & 8,952 & 9,278 \\
    DSYMM   & 2,233 & 4,928 & 7,346 & 9,295 & 9,584 \\
    DSYRK   & 1,499 & 3,838 & 5,930 & 8,129 & 9,116 \\
    DSYR2K  & 3,159 & 4,848 & 7,050 & 8,836 & 9,605 \\
    DTRMM   & 1,300 & 2,702 & 4,444 & 6,716 & 7,840 \\
    DTRSM   &   240 &   446 &   815 & 1,270 & 1,920 \\
    DSYRKX  & 1,337 & 3,060 & 4,934 & 6,878 & 8,491 \\
    DTRTRMM & 1,000 & 1,838 & 3,283 & 5,207 & 6,808 \\
    \bottomrule
  \end{tabular*}

  \par\smallskip
  \begin{minipage}{\linewidth}
    \footnotesize
    Throughputs are computed using the leading-order FLOP counts:
    $2N^3$ for DGEMM, DSYMM, and DSYR2K;
    $N^3$ for DSYRK, DSYRKX, DTRMM, and DTRSM;
    and $\frac{2}{3}N^3$ for DTRTRMM (full-matrix output).
  \end{minipage}
\end{table}

\begin{table}[htbp]
  \centering
  \caption{Performance of cuBLAS and cuSOLVER on an NVIDIA
    GeForce RTX 5060 Ti with FP64 emulation configured to
    use the Eager strategy and a fixed emulation mantissa
    bit count of 55. All values are in GFLOPS.}
  \label{tab:nvidia-eager55-gflops}

  \small
  \renewcommand{\arraystretch}{1.1}
  \begin{tabular*}{\linewidth}{@{\extracolsep{\fill}}lrrrrr@{}}
    \\
    \toprule
    BLAS Routine & \multicolumn{5}{c}{Matrix order: $N$} \\
    \cline{2-6}
     & 1,024 & 2,048 & 4,096 & 8,192 & 16,384 \\
    \midrule
    DGEMM  & 3,245 & 5,302 & 7,356 & 9,169 & 9,398 \\
    DSYMM  &   297 &   334 &   344 &   346 &   350 \\
    DSYRK  &   315 &   331 &   343 & 1,153 & 2,016 \\
    DSYR2K &   381 &   377 &   390 & 1,290 & 2,219 \\
    DTRMM  &   314 &   335 &   343 &   347 &   351 \\
    DTRSM  &   313 &   617 & 1,204 & 2,145 & 3,542 \\
    DSYRKX &   374 &   376 &   389 & 1,292 & 2,218 \\
    LAUUM  &   189 &   409 &   733 & 1,155 & 1,580 \\
    \bottomrule
  \end{tabular*}

  \par\smallskip
  \begin{minipage}{\linewidth}
    \footnotesize
    LAUUM is provided by cuSOLVER; all other routines are
    provided by cuBLAS.
    The cuBLAS routines use the same leading-order FLOP counts
    as in Table~\ref{tab:gemmul8-accmode-gflops}.
    LAUUM uses $\frac{1}{3}N^3$ FLOPs for upper-triangular output.
    The Eager/55-bit configuration does not imply that
    emulation is used by every kernel.
  \end{minipage}
\end{table}

For DGEMM, both implementations achieved comparable performance,
with peak measured throughputs of 9.28 TFLOPS for GEMMul8
and 9.40 TFLOPS for cuBLAS, both at \(N=16{,}384\).
However, substantial performance differences are observed
for several other routines.
At the same matrix order, GEMMul8 achieves speedups over
cuBLAS of approximately $27.3\times$ for DSYMM, $22.3\times$ for DTRMM,
$4.52\times$ for DSYRK, $4.33\times$ for DSYR2K, and $3.83\times$ for DSYRKX.
In contrast, cuBLAS achieves approximately $1.84\times$ times
the throughput of GEMMul8 for DTRSM.

The two implementations used different accuracy controls:
GEMMul8 used 14 moduli for INT8-based computation, whereas
the NVIDIA libraries were configured with an emulation
mantissa bit count of 55.
These settings alone do not establish equivalent numerical
accuracy.
The reported performance ratios should therefore be interpreted
as comparisons of the specified configurations, rather than
as speedups at matched accuracy.
A comparison at matched accuracy would require both
implementations to be assessed against a common error criterion.

For the larger matrices, the throughput of cuBLAS DSYMM
and DTRMM leveled off at approximately 350 GFLOPS, in marked
contrast to that of DGEMM.
The cuBLAS implementations of DSYRK, DSYR2K, and DSYRKX
exhibited substantial throughput increases between
\(N=4{,}096\) and \(N=8{,}192\), but remained considerably
slower than their GEMMul8 counterparts at \(N=16{,}384\).
These observations highlight differences in the performance
scaling of the routines; however, throughput measurements
alone do not establish whether individual kernels use
emulation or explain the underlying implementation choices.

GEMMul8's DTRTRMM and cuSOLVER's LAUUM should be compared
with care.
At \(N=16{,}384\), they achieved 6,808.8 and 1,580.9 GFLOPS,
respectively.
In these experiments, DTRTRMM produced full-matrix output,
whereas LAUUM produced only upper-triangular output.
Their reported throughputs are normalized using
$\frac{2}{3}N^3$ and $\frac{1}{3}N^3$ FLOPs, respectively.
Consequently, the ratio of their GFLOPS values does not
directly represent an execution-time speedup.

These results highlight the importance of implementation
choices when applying low-precision emulation to dense
matrix operations.
Under the tested configurations, GEMMul8 substantially
outperformed the CUDA libraries for several structured
matrix products, whereas cuBLAS performed better for DTRSM.
Overall, the results demonstrate the potential of
Ozaki Scheme II for accelerating dense matrix operations
beyond DGEMM.

\section {Stress-testing emulated floating-point arithmetic at the linear solver level}
\label{sec:mxpacc}

\authoraffil{Piotr Luszczek}{MIT Lincoln Laboratory and the University of Tennessee, Knoxville, USA}
\label{sec:piotr}


\newcommand{\mtx}[1]{\boldsymbol{#1}}
\newcommand{\vct}[1]{\boldsymbol{#1}}
\newcommand{\nrminf}[1]{{\|{#1}\|}_{\infty}}

\begin{figure}[htb]
\centering
\includegraphics[width=.49\linewidth]{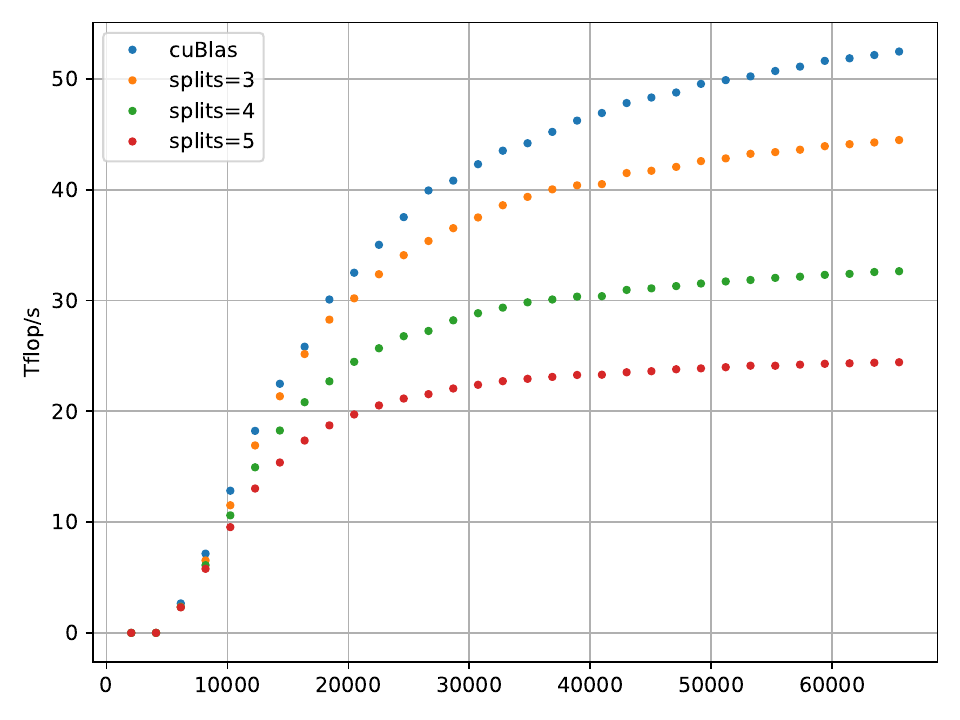}
\includegraphics[width=.49\linewidth]{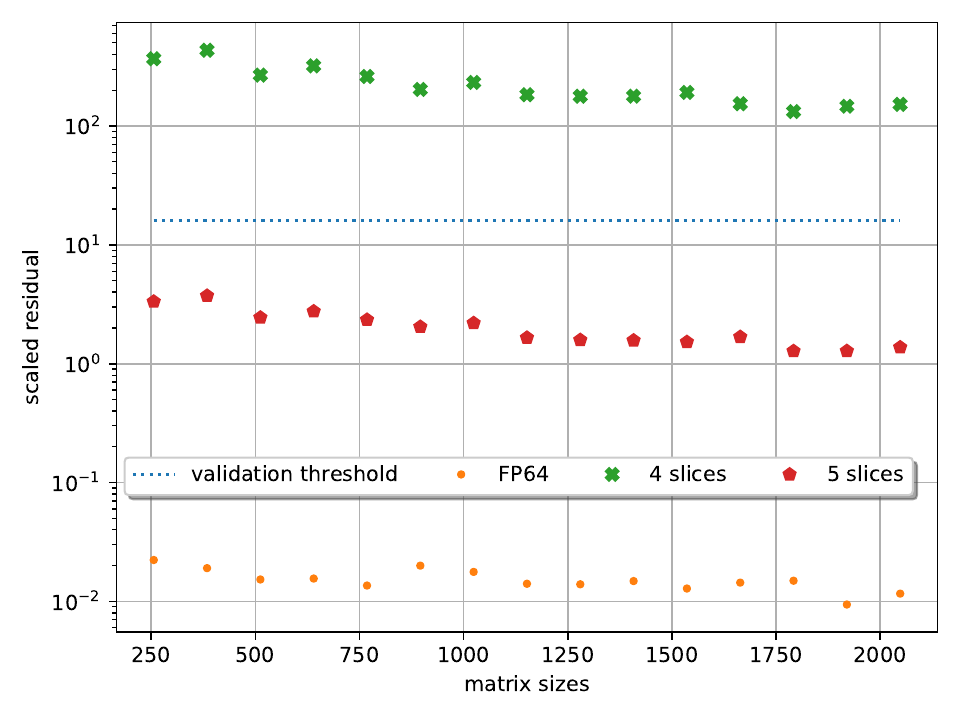}
\caption{Performance (left) and accuracy (right) of a linear solver
using matrix multiply on GPU implementing Ozaki I with 3, 4, and 5
slices compared against FP64 implementation of matrix multiply (also on
GPU). CPU was used for the remaining operations, all performed with
FP64.}
\label{fig:h100ozk}
\end{figure}

When solving a general system of $n$ linear equations

\begin{equation}
  \mtx A \vct x = \vct b
\label{eqn:axb}
\end{equation}

in either real
($\mtx A \in \mathbb R ^{n \times n}$ and $\vct x, \vct b \in \mathbb R^n$)
or complex
($\mtx A \in \mathbb C ^{n \times n}$ and $\vct x, \vct b \in \mathbb C^n$)
domain with an unknown solver, we would like to have a reliable measure
of success and it is agreed upon~\cite{demmelStabilityBlockAlgorithms1992,demmelStabilityBlockLU1995}
that properly scaled residual $Ax-b$ serves this purpose:
\begin{equation}
\text{\tt scaled\_residual}
=
\frac
{ \nrminf{\mtx A\vct x - \vct b} }
{ \nrminf{\mtx A} \nrminf{\vct b} + \nrminf{\vct x} }
\frac 1 { n \epsilon }
\label{eqn:sres}
\end{equation}
assuming non-zero matrices and vectors:
$\nrminf{\mtx A}, \nrminf{\vct x}, \nrminf{\vct b} > 0$ and
floating-pint roundoff $\epsilon$. The metric is robust and holds even
if the matrix $\mtx A$ is singular assuming that the solver returns a
suitable $x$ that minimizes $\nrminf { \mtx A \vct x - \vct b }$ through
for example least squares solve. \texttt{scaled\_residual} is of order
$O(1)$ and often is set to about $10$.
While testing for accuracy and/or performance, matrix entries are
typically drawn from a uniform distribution~\cite{dongarra2003hpl} but
could be generated in more complex fashion for mixed precision
solvers~\cite{hplmxp,dongarra2026hplmxp} and thus we start with
random matrices uniformly distributed around $0$ and not exceeding $1/2$
in absolute value.

The first NVIDIA GPU to showcase the potential of the Ozaki Scheme I was
the Blackwell architecture with much improved INT8 tensor units capable
of accumulating results into INT32. Figure~\ref{fig:h100ozk} illustrates
that point directly by providing performance and accuracy results from a
linear solver on the earlier platform: Hopper H100. The FP64 performance
(left side of the figure) dominates due to the strong hardware support
from FP64 tensor cores introduced in Ampere platform. Accuracy is also
dominated by FP64 whose \texttt{scaled\_residual} is on the order of
$10^{-2}$ and with 5 slices Ozaki I barely achieves acceptable value
just below the prescribed threshold of $16$. This sparked the need for
additional investigation into the numerical causes and detection
strategies of such a behavior.

Starting in late 2025, various forms of emulation became fully
integrated into the vendor libraries for GPUs. NVIDIA's CUDA release 13
saw two emulation methods in the mainline software release: bf16x9 and
fixed-point emulation through Ozaki Scheme I. The availability of these
implementations spans both FP32 and FP64 precisions as well as real and
complex domains though the coverage may not yet be uniform across all
possible configurations. This leads directly to the need of
understanding the influence of the available and potential
mixed-precision implementations on the linear solvers that are build on
these capabilities.

Grading BLAS efforts~\cite{demmel2026blasgrade} focus on the individual
routines and assign quality scores in isolation. In such a testing
context, the input matrices can customized in an arbitrary manner thus
triggering many kinds of error conditions that may be present in a
particular BLAS implementation. At the solver
level~\cite{luszczek2025factozk},  there is much less control over the
inputs to BLAS routines, which are controlled by the solver code
instead. In fact, the system from Eq.~\ref{eqn:axb} is often solved by
attempting one of the factorizations: LU, Cholesky, QR, or LDLT for
general, symmetric positive, rectangular/rank-deficient, or symmetric
indefinite matrices, respectively. These factorization have two distinct
features that aide with numerical stability and interact directly with
the properties of the matrices passed to BLAS. Firstly, a pivoting
strategy adjusts the ordering of rows and/or columns to improving the
quality of the diagonal element serving as a pivot: the original $A$
becomes $P \times A \times \Pi$ with matrices $P$ and $\Pi$ are
suitably-sized permutation matrices for rows and columns, respectively.
Any issues with the input matrix $A$ elements $a_{ij}$ are most likely
abated by these permutations.  Secondly, the pivot is used by all the
above factorizations to scale the input matrices' entries to attenuate
the propagation of numerical errors.  This further eases the pressure on
the quality of the BLAS implementation because the solver performs a
form of data preconditioning. Finally, more advanced solvers also add an
equilibration step prior to the factorization further improving the
numerical quality of matrices passed on to BLAS. The question arises
whether it is still possible to pick a matrix with problematic elements
that could expose issues in the underlying BLAS implementation such as
the known problem with varying ranges of matrix elements causing large
cancellation errors due to a limited precision of emulation. The answer
is positive but the matrix families with such properties need a special
construction~\cite{luszczek2025factozk} which we summarize next.

A now classic matrix showing an exponential element growth in a LU
factorization, even when partial pivoting is used, is often attributed
to Wilkinson's early work on stability of numerical
algorithms~\cite{wilkinsonRoundingErrorsAlgebraic1963,wilkinsonAlgebraicEigenvalueProblem1965}.
A 5-by-5 exponential growth Wilkinson matrix has the following form:
\begin{equation}
\text{Wilkinson}_5 =
\left[ \begin{array}{ r r r r r }
 1 &  0 &  0 &  0 & 1 \\
-1 &  1 &  0 &  0 & 1 \\
-1 & -1 &  1 &  0 & 1 \\
-1 & -1 & -1 &  1 & 1 \\
-1 & -1 & -1 & -1 & 1 \\
\end{array} \right].
\label{eqn:wilk}
\end{equation}
To summarize, a lower-triangular matrix with $1$'s on the
diagonal, $-1$'s below the diagonal is combined with a column of $1$'s
that are put above the diagonal in the last column.  First, we observe
that originally, Turing showed~\cite{turing1948rounderrmtx} the inverse
of such a matrix has the largest element $2^{n-2}$ for an $n$-by-$n$
dimensioned example. For $n=5$ we get
\begin{equation}
\text{Turing}_5 =
\left[ \begin{array}{ r r r r r }
 1 &  0 &  0 &  0 & 0 \\
-1 &  1 &  0 &  0 & 0 \\
-1 & -1 &  1 &  0 & 0 \\
-1 & -1 & -1 &  1 & 0 \\
-1 & -1 & -1 & -1 & \phantom{-}1 \\
\end{array} \right]^{-1}
=
\left[ \begin{array}{ r r r r r }
 1 &  0 &  0 &  0 & 0 \\
 1 &  1 &  0 &  0 & 0 \\
 2 &  1 &  1 &  0 & 0 \\
 4 &  2 &  1 &  1 & 0 \\
 8 &  4 &  2 &  1 & 1 \\
\end{array} \right].
=
\left[ \begin{array}{ r r r r r }
 1 &  0 &  0 &  0 & 0 \\
 2^0 &  1 &  0 &  0 & 0 \\
 2^1 &  2^0  &  1 &  0 & 0 \\
 2^2 &  2^1 &  2^0 &  1 & 0 \\
 2^3 &  2^2 &  2^1 &  2^0 & 1 \\
\end{array} \right].
\label{eqn:wilk0}
\end{equation}
There is exponential element growth in the bottom row and it is the
consequence of the summation of all previous column elements of the
inverse matrix.

The element growth can be limited with the number of $-1$'s below the
diagonal: this is the parameter $d$ (or \emph{degree}). For $n=5$ and
$d=2$ we have
\begin{equation}
\text{ParaWilk}_n(d)
=
\left[ \begin{array}{ r r r r r }
 1 &  0 &  0 &  0 & 0 \\
-1 &  1 &  0 &  0 & 0 \\
-1 & -1 &  1 &  0 & 0 \\
 0 & -1 & -1 &  1 & 0 \\
 0 &  0 & -1 & -1 & 1 \\
\end{array} \right]^{-1}
=
\left[ \begin{array}{ r r r r r }
 1 &  0 &  0 &  0 & 0 \\
 1 &  1 &  0 &  0 & 0 \\
 2 &  1 &  1 &  0 & 0 \\
 3 &  2 &  1 &  1 & 0 \\
 5 &  3 &  2 &  1 & 1 \\
\end{array} \right],
\label{eqn:wilkd}
\end{equation}
which indicates that the numbers in subsequent columns form the
Fibonacci sequence: $F_n = F_{n-1} + F_{n-2}$. This is still an
exponentially growing sequence but at the same time it grows
exponentially slower than the original. In fact, we can regulate the
base of the growth exponent by adjusting the parameter $d$ because the
growth of values in the inverse matrix is determined by a generalized
Fibonacci sequence $G^{(d)}_n$:
\begin{equation}
G^{(d)}_n = \sum_{i=1}^d G_{n-i}.
\label{eqn:genfib}
\end{equation}
It is trivial to show that $F_n \equiv G^{(2)}_n$ and $G^{(n)}_n=2^n$
when we set $G^{(n)}_0=1$ and $G^{(n)}_i = 2^{i-1}$ for $1 \le i \le n$.

The next characteristic of the Wilkinson growth is a long running
sequence of $1$'s that allows expansion of a long sequence with
geometric doubling. By using the $d$ parameter we are able to limit the
exponent base by choosing the right sequence $G^{(d)}_n$. To limit the
sequence's length, we use blocking factor $b$. Consider an example with
$n=5, d=5$ and a blocking factor $b=2$:
\begin{equation}
\text{ParaWilk}_5(5,3)^{-1}
=
\left[ \begin{array}{ r r r r r }
 1 &  0 &  1 &  0 & 1 \\
-1 &  1 &  1 &  0 & 1 \\
-1 & -1 &  1 &  0 & 1 \\
-1 & -1 & -1 &  1 & 1 \\
-1 & -1 & -1 & -1 & 1 \\
\end{array} \right]^{-1}
=
\left[ \begin{array}{ r r r r r }
\frac{1}{2}&-\frac{1}{5}&-\frac{1}{5}&  0 & 0 \\
0 & \frac{1}{2}&-\frac{1}{2}&  0 & 0 \\
0 &  0 & \frac{1}{2}&-\frac{1}{5}&-\frac{1}{5}\\
0 &  0 &  0 & \frac{1}{2}&-\frac{1}{2}\\
\frac{1}{2}& \frac{1}{5}&-\frac{1}{5}& \frac{1}{5}&\frac{1}{5}\\
\end{array} \right],
\label{eqn:wilkb}
\end{equation}
where the blocking factor $b=2$ is the length of the sequence with
exponential element growth in the matrix' inverse.

\begin{table}[htb]
\caption{Scaled residual error for a solve of a system of linear
equations with a new data generation scheme
ParaWilk$_{256}(d=4,b=15,\alpha=1/2)$. Passing value is assumed to be
$16.0$ and requires at least 7 INT8 splits. The bottom row shows result
with hardware-native FP64.}
\centering
\begin{tabular}{ c r }
\\
\toprule
INT8 splits & Scaled residual \\
\midrule
3 & 26464646.4755162261 \\
4 & 341348.2056036110 \\
5 & 3798.4563646804 \\
6 & 39.1393959359 \\
\midrule
7 & 0.3245150561 \\
8 & 0.0030077355 \\
9 & 0.0001860455 \\
\midrule
FP64 (cuBLAS) & 0.0002377248 \\
\bottomrule
\end{tabular}
\label{tab:sresozk}
\end{table}

Finally, we eluded earlier that the geometric sequences formed in our
parametrized form of the Wilkinson matrix  ParaWilk$_n(d)$ depend on the
initial value in the upper part of the matrix: the initial value
$\alpha$. We thus replace those upper-part initial $1$'s with the third
and final parameter $\alpha$. We arrive at the
3-parameter formulation that we refer to as ParaWilk$_n(d,b,\alpha)$.

To force computations on all elements of the matrix, we
add random entries where the ParaWilk matrix has $0$ elements. The final
form of $A$ for Eq.~\ref{eqn:axb} uses uniform random numbers between
$0$ and $1$ or $U(0, 1)$ and may be denoted as
\begin{equation}
A \sim ( 1 - \text{ParaWilk}(d,b,\alpha) ) \odot 2U^2(0,1) + \text{ParaWilk}(d,b,\alpha).
\label{eqn:rndgen}
\end{equation}
where $\odot$ is Hadamard product or element-wise multiply.

\begin{table}[htb]
\caption{Selected parameter values of the ParaWilk$_{n}(d, b, \alpha)$
family of matrices and the scaled residual value after LU factorization
and solve using the integer splitting emulation of FP64. We used
$\alpha=1$ for experiments in the table.}
\centering
\begin{tabular}{ c c c c c c c }
\toprule
$n$ & \multicolumn{3}{c}{$6$ splits} & \multicolumn{3}{c}{$7$ splits} \\
\midrule
    &     &     & Scaled   &     &     & Scaled \\
    & $d$ & $b$ & residual & $d$ & $b$ & residual \\
\midrule
256 & 4 & 15 & 39.1 & 10 & 15 & 17.3 \\
384 & 4 & 18 & 19.3 & 11 & 12 & 18.9 \\
512 & 6 & 16 & 19.6 & 12 & 16 & 17.6 \\
640 & 7 & 22 & 21.7 & 13 & 16 & 24.1 \\
768 & 6 & 19 & 17.6 & 13 & 25 & 19.3 \\
896 & 8 & 15 & 40.3 & 14 & 28 & 19.0 \\
1024 & 8 & 23 & 22.4 & 15 & 19 & 16.3 \\
1152 & 8 & 15 & 40.5 & 16 & 18 & 18.2 \\
1280 & 8 & 16 & 25.8 & 16 & 30 & 18.9 \\
1408 & 9 & 16 & 22.2 & 18 & 22 & 24.6 \\
1536 & 9 & 28 & 27.5 & 17 & 23 & 26.3 \\
1664 & 11 & 19 & 40.6 & 17 & 26 & 16.7 \\
1792 & 10 & 23 & 16.5 & 19 & 23 & 61.6 \\
1920 & 10 & 15 & 17.0 & 18 & 20 & 38.8 \\
2048 & 11 & 23 & 20.7 & 19 & 26 & 19.3 \\
\bottomrule
\end{tabular}
\label{tab:paramssres}
\end{table}

A quick test of the effects of the parametrized family of matrices
\[
\text{ParaWilk}_n(d , b , \alpha)+\text{\tt upper\_triangular}(U(0,1))
\]
is shown in Table~\ref{tab:sresozk}. Clearly, the emulation required as
many as $7$ splits to reach the passing value of the scaled residual
from Eq.~\ref{eqn:sres}, which is prohibitive from the performance
standpoint as shown in Figure~\ref{fig:h100ozk}. Additionally, as many
as $9$ splits were needed to reach the same value of the scaled residual
as was achieved with the hardware-native FP64 which is shown in the
bottom row of the table.

A more general question is addressed with the experiment whose results
are shown in Table~\ref{tab:paramssres}. Is it possible to select
matrix elements so that the $7$-split emulation fails to reach the
prescribed threshold value of $14$ for the scaled residual?
The answer is positive as shown earlier~\cite{luszczek2025factozk}.
The general result is that the values of $d$, or the number of elements
in the $G^{(d)}_n$ sequence, are monotonically increasing with $n$ in a
faster-than-logarithmic rate.  On the other hand, the blocking parameter
$b$ is non-monotonic but its growth is bound by the same growth order.
This is a positive indicator that the data generator based on
ParaWilk$_n(d, b, \alpha)$ is suitable for testing emulation for larger
matrix sizes. It can also be scaled to an arbitrary application matrices
without issues thus providing an important contribution to the numerical
analysis toolbox for mixed-precision solvers.

\FloatBarrier

\section{Right precision, right place: Rethinking HPC applications with adaptive mixed precisions}
\label{sec:adaptive-mixed-precision}
\authoraffil{Hatem Ltaief}{King Abdullah University of Science and Technology, Saudi Arabia}

\subsection{Motivation and Approach}

Scientific computing has traditionally relied on double-precision arithmetic to ensure numerical reliability. However, the emergence of modern GPU architectures, with computational units increasingly optimized for low-precision arithmetic, challenges the assumption that full precision is always necessary. Originally designed to accelerate artificial intelligence (AI) workloads, these hardware capabilities offer significant opportunities for scientific applications, providing higher computational throughput, reduced memory footprints, and lower energy consumption.

The central question is therefore not whether lower precision can accelerate scientific computations, but rather how much precision is actually required to obtain scientifically meaningful results. Many applications routinely oversolve intermediate numerical problems by enforcing uniform double precision throughout their computational pipelines. Yet, the accuracy required by an intermediate operation does not necessarily match that of the final physical or statistical quantities of interest. Allocating computational resources to unnecessary precision can increase algorithmic complexity, memory consumption, and energy expenditure without improving application-level accuracy.

We advocate an application-driven adaptive mixed-precision approach that allocates numerical precision according to the sensitivity and requirements of individual computations. Rather than recovering every digit potentially lost during low-precision arithmetic, our objective is to identify the minimum precision required to preserve application-worthy accuracy. This is particularly relevant to scientific applications relying on numerical linear algebra, including direct solvers based on matrix factorizations.

Our approach exploits the tiled structure of numerical algorithms. A matrix is partitioned into smaller submatrices, or tiles, which become the units of computation, storage, and precision management. The algorithm is expressed as a directed acyclic graph (DAG) of fine-grained computational tasks, exposing parallelism and data dependencies. We leverage the dynamic runtime system PaRSEC to orchestrate not only task scheduling but also precision selection and conversion. Before executing a task, the runtime ensures that its input tiles are represented using the appropriate arithmetic format. Results can subsequently be converted into a different storage representation, depending on their expected numerical significance and downstream usage.

This integration of precision management into the execution graph distinguishes our approach from conventional mixed-precision algorithms based on iterative refinement~\cite{carson}. The latter typically perform a factorization in lower precision and use higher-precision residual computations and correction steps to recover the accuracy of a full-precision solution. While effective when full-precision solution accuracy is required, this strategy introduces additional computational work and may require maintaining multiple representations of the matrix. In contrast, our objective is to avoid unnecessary precision altogether, retaining higher precision only where numerically justified. Tile-level precision metadata and on-demand conversions allow the runtime to manage data representations without requiring a permanent full-matrix copy for every precision. This reduces both the memory footprint and potentially unnecessary data movement.

\subsection{From Initial Precision Assignment to Online Adaptivity}

An important foundation for our tile-centric strategy is the data-dependent precision selection framework discussed by Higham and Mary~\cite{higham2022mixed}. Consider a matrix $A$ partitioned into $n_T \times n_T$ tiles, with $A_{ij}$ denoting an individual tile. Let $u_h$ and $u_l$ represent the unit roundoffs of higher and lower precision, respectively, with $u_l > u_h$. A sufficient criterion for representing a tile in lower precision is

\begin{equation}
    n_T \frac{\|A_{ij}\|_F}{\|A\|_F}
    <
    \frac{u_h}{u_l}.
    \label{eq:tile-precision}
\end{equation}

The criterion compares the Frobenius norm contribution of an individual tile against an estimate of the norm of the entire matrix. Tiles contributing relatively little to the global norm can tolerate larger relative rounding errors, whereas numerically significant tiles should retain higher precision. This provides a mathematically motivated initial precision assignment, which can be generalized to multiple precision levels.

However, an initial classification is not necessarily optimal throughout a matrix computation. During a factorization, successive Schur-complement updates modify trailing matrix tiles, potentially increasing or decreasing their numerical significance. A tile initially considered suitable for low precision may therefore require promotion as its norm contribution increases. Conversely, tiles whose contribution decreases can be demoted to reduce computational and storage costs.

We address this limitation through online numerical monitoring. Tile
norms and their contributions to the global matrix representation are
reevaluated during execution, allowing precision assignments to evolve
with the computation. PaRSEC integrates these decisions into its task
scheduling and data management mechanisms. When a tile is promoted or
demoted, the runtime updates its precision metadata, orchestrates the
necessary conversions, and schedules subsequent operations using
compatible computational kernels. Precision consequently becomes a
dynamic property of the data rather than a static property of the
algorithm. This approach connects numerical error control with runtime
execution, while avoiding unnecessary conversions through the runtime's
knowledge of task dependencies and data
lifetimes~\cite{cao2021leveraging}.

\subsection{A Journey Toward Adaptive Precision in Scientific Applications}

Our experience with mixed precision illustrates the evolution from application-specific, manually tuned configurations toward automated, dynamically adaptive numerical algorithms.

One of our early explorations targeted computational astronomy, specifically tomographic reconstructors for adaptive optics systems. Ground-based telescopes must compensate for atmospheric turbulence that distorts incoming wavefronts and degrades image quality. This requires computationally demanding linear algebra operations, including dense matrix factorizations, whose cost increases significantly with the number of wavefront sensors. In~\cite{doucet2019mixed}, the authors demonstrated the potential of NVIDIA V100 Tensor Cores to accelerate these computations. However, precision choices were largely static and manually determined based on the problem structure and expected numerical behavior. Although this represented an important proof of concept, the approach was rudimentary and difficult to generalize, highlighting the need for automated precision selection.

A subsequent step involved geospatial statistics and climate-related applications, where adaptive mixed precision became an integral component of the numerical algorithm and runtime execution. Geostatistical modeling relies on large covariance matrices to estimate spatial and spatiotemporal dependencies from environmental observations. Maximum likelihood estimation (MLE), for example, repeatedly requires Cholesky factorization of symmetric positive-definite matrices, with cubic computational complexity and quadratic storage requirements. The spatial correlation structure of these matrices provides opportunities for reduced-precision computation, but precision selection based solely on tile position is insufficient.

By integrating tile-centric adaptive precision into ExaGeoStat~\cite{abdulah2022geostatistics} and leveraging PaRSEC~\cite{parsec_ecp} for task scheduling and on-demand precision conversions, we demonstrated substantial acceleration while preserving application-worthy statistical accuracy. The three-precision Cholesky implementation achieved up to $2.64\times$ speedup on NVIDIA GPU-equipped Summit compared with its double-precision counterpart.

More recently, we extended this methodology to non-IEEE microscaling (MX) formats, originally developed to accelerate AI training and inference. Unlike conventional floating-point representations, microscaling formats combine low-precision floating-point values with shared scaling factors over small groups of elements. We incorporated MXFP4 and MXFP8 into error-controlled Cholesky factorization, extending adaptive precision selection to account for the numerical effects of block scaling and reduced dynamic range~\cite{abdurakhmanov2026mx}. This enables scientific solvers to exploit emerging GPU hardware capabilities while explicitly controlling numerical accuracy.

We further explored a software implementation of MXFP16, providing an intermediate representation between FP8 and conventional FP32 arithmetic and storage. This extends the available precision hierarchy when more aggressive low-precision formats cannot satisfy the required numerical tolerance. Beyond exploiting native hardware support, software-defined formats also offer opportunities for future hardware/software co-design. Collectively, these developments demonstrate that adaptive precision should not be restricted to conventional IEEE floating-point formats, but should exploit a heterogeneous collection of numerical representations according to computational and storage requirements.

\subsection{Toward Trustworthy Adoption by Scientific Applications}

The transition from manually tuned mixed-precision configurations to dynamically adaptive, error-controlled algorithms emphasizes the importance of automation. Scientific application developers should not be expected to manually identify the appropriate precision for every computational kernel or matrix tile, manage multiple data representations, and continuously validate numerical perturbations. Instead, numerical libraries and runtime systems should meet application developers halfway by providing abstractions through which they can express application-level accuracy requirements. The underlying infrastructure can then manage precision selection, online monitoring, data conversions, and hardware-specific execution.

Equally important is establishing confidence that numerical accuracy is preserved at the application level. Error estimates and kernel-level guarantees should be complemented by validation of the final physical or statistical quantities of interest. Performance assessments must also consider the complete execution pipeline, including conversion overheads, data movement, memory consumption, communication, and task scheduling, rather than focusing exclusively on floating-point throughput.

Ultimately, adaptive mixed precision should become a routine capability of scientific computing software rather than a specialized optimization requiring extensive numerical expertise. By combining error-controlled algorithms, tile-level precision adaptivity, and runtime-managed data representations, scientific applications can exploit low-precision hardware features without compromising their scientific objectives. The guiding principle is simple: \emph{spend computational resources on accuracy where it matters, rather than enforcing maximum precision everywhere by default.}

\section{Inexact yet accurate eigensolver: Unlocking low precision for efficient quantum modeling of materials at scale}
\authoraffil{Phani Motamarri}{Indian Institute of Science, India}


\providecommand{\bA}{\mathbf{A}}
\providecommand{\bB}{\mathbf{B}}
\providecommand{\bD}{\mathbf{D}}
\providecommand{\bH}{\mathbf{H}}
\providecommand{\bM}{\mathbf{M}}
\providecommand{\bP}{\mathbf{P}}
\providecommand{\bR}{\mathbf{R}}
\providecommand{\bS}{\mathbf{S}}
\providecommand{\bX}{\mathbf{X}}
\providecommand{\bY}{\mathbf{Y}}
\providecommand{\bZ}{\mathbf{Z}}
\providecommand{\bDel}{\boldsymbol{\Delta}}
\providecommand{\bLam}{\boldsymbol{\Lambda}}



\subsection{Motivation and approach}

Large Hermitian eigenvalue problems are central to computational science. The extremal eigenpairs of these matrices encode ground states in quantum mechanics, instability modes in fluid and plasma flows, and vibration modes in elastodynamics. In many applications, only a small part of the extreme end of the spectrum is required.  Modern GPUs deliver far higher throughput in FP32, TF32 and lower formats than in FP64. Yet iterative eigensolvers have struggled to exploit this. Though mixed precision has been used in orthogonalization and Rayleigh--Ritz step, the matrix--multivector products dominating the desired eigensubspace construction have stayed in FP64, because errors there limit the attainable accuracy.

Chebyshev Filtered Subspace Iteration (ChFSI)~\cite{Zhou2006} is the
method of choice for solving large sparse eigenproblems from real-space
discretizations of eigenproblems, where good preconditioners are scarce
and one has an evolving matrix inside an outer nonlinear iteration. For
a generalized problem $\bA\mathbf{u}=\lambda\bB\mathbf{u}$, ChFSI
applies a scaled Chebyshev polynomial $C_p(\bH)$ of $\bH=\bB^{-1}\bA$ to
the current subspace $\bX^{(i)}$ via the following three-term recurrence
(desired eigenvalue range $[a,b]$ is mapped onto $[-1,1]$ through
$\sigma_{k+1} = (2/\sigma_0 - \sigma_k)^{-1}$ with half width
$e=(b-a)/2$ and half point $c=(a + b) / 2$ by setting $\sigma_0 =
\sigma_1 = e / (a-c)$)
\begin{equation}
\bY_{k+1} = \tfrac{2\sigma_{k+1}}{e}\left(\bH\bY_k - c\,\bY_k\right) - \sigma_k\sigma_{k+1}\bY_{k-1},
\qquad \bY_0=\bX^{(i)},
\end{equation}
which amplifies the wanted part of the spectrum, followed by a Rayleigh--Ritz projection. If $\bH\bY_k$ is evaluated inexactly (in low precision, or with an approximate inverse $\bD^{-1}\approx\bB^{-1}$), the filtered subspace carries an error $\bDel_p$. If $\theta_i$ denotes the largest principal angle between the trial subspace and the wanted eigenspace, our prior work~\cite{Kodali2026CPC} showed that
\begin{equation}
\tan\theta_{i+1} \le
\Bigl(\frac{|C_p(\lambda_{n+1})| + \|\hat{\bDel}_p\|\csc\theta_i}{|C_p(\lambda_n)| - \|\hat{\bDel}_p\|\sec\theta_i}\Bigr)\,\tan\theta_i ,
\end{equation}
so the angle keeps decreasing only while $|C_p(\lambda_n)|-|C_p(\lambda_{n+1})| > \|\hat{\bDel}_p\|(\sec\theta_i+\csc\theta_i)$. In standard ChFSI, $\|\hat{\bDel}_p\|\le \gamma_m\eta_p+\zeta\tilde\eta_p$ (with $\gamma_m$ governed by the unit roundoff and $\zeta=\|\bD^{-1}-\bB^{-1}\|$) does not decrease as the iteration converges; since $\csc\theta_i\to\infty$ as $\theta_i\to 0$, the condition is eventually violated and the residual \emph{stagnates} at a floor set by the approximation error.

\textbf{Key idea of R-ChFSI.} The residual-based reformulation (R-ChFSI)~\cite{Kodali2026CPC} rewrites the recurrence in terms of weighted residuals $\bZ_k=\bD\big(\bY_k-\bX^{(i)}C_k(\bLam^{(i)})\big)$, which vanish as the Ritz pairs $(\bX^{(i)},\bLam^{(i)})$ converge. With $\bR=\bA\bX^{(i)}-\bB\bX^{(i)}\bLam^{(i)}$ and $\bLam_k=C_k(\bLam^{(i)})$,
\begin{equation}\label{eqn:rchsfi_recur}
\bZ_{k+1} = \tfrac{2\sigma_{k+1}}{e}\left(\bA\bD^{-1}\bZ_k - c\,\bZ_k\right) - \sigma_k\sigma_{k+1}\bZ_{k-1} + \tfrac{2\sigma_{k+1}}{e}\,\bR\bLam_k,
\qquad \bZ_0=\mathbf{0},\ \bZ_1=\tfrac{\sigma_1}{e}\bR,
\end{equation}
and the filtered subspace is recovered as $\bY_p=\bD^{-1}\bZ_p+\bX^{(i)}\bLam_p$. The algorithm is algebraically equivalent to ChFSI in exact arithmetic, but the expensive, inexact product now acts on a quantity whose norm tends to zero, while the small terms $\bR$ and $\bLam_k$ are kept in FP64. Consequently $\|\hat{\bDel}_p\| \le (\gamma_m\eta_p+\zeta\tilde\eta_p)\|\hat\bR\| \le 2\|\hat\bH\|(\gamma_m\eta_p+\zeta\tilde\eta_p)\sin\theta_i$, and the convergence condition becomes
\begin{equation}
|C_p(\lambda_n)|-|C_p(\lambda_{n+1})| > 2\|\hat\bH\|\left(\gamma_m\eta_p+\zeta\tilde\eta_p\right)(1+\tan\theta_i),
\end{equation}
whose right-hand side \emph{decreases} with $\theta_i$: once satisfied, it holds for all subsequent iterations. The filtering error decays in tandem with the residual, so the converged accuracy is decoupled from the precision of the matrix--multivector products and from the quality of the approximate inverse.  Controlled experiments confirm that when the filter uses a perturbed operator $\tilde{\bA}$ with $\varepsilon=\|\tilde{\bA}-\bA\|_2$, or an approximate inverse with error $\zeta$, ChFSI stagnates at residuals of $\mathcal{O}(\varepsilon)$ or $\mathcal{O}(\zeta)$, whereas R-ChFSI converges to machine precision~\cite{Kodali2026CPC}


\textbf{From R-ChFSI method to application.} 
 Quantum modeling of materials using density functional theory (DFT) involve repeated solution of large generalized eigenproblems with up to tens of thousands of extreme eigenpairs, where the subspace construction step in computing the desired eigenspace using Chebyshev filter dominates the cost for most practical application. To this end, an exact inverse of the overlap matrix is unaffordable, and furthermore, the filter's matrix-vector products involving inter-GPU communication are exactly where low precision computations and data-movement pays off. This makes materials modelling application both a demanding testbed for R-ChFSI and an application where tolerance of matrix-vector products to inexactness translates directly into reduction into time-to-solution.

\subsection{Quantum modelling of materials --- nonlinear eigenvalue problem}

Kohn--Sham density functional theory (DFT) reduces the exponentially complex interacting many-electron Schr\"odinger problem to an equivalent problem of non-interacting electrons in an effective mean field governed by the electron density $\rho(\mathbf{x})$. The result is solving a nonlinear eigenvalue problem $\big(-\tfrac12\nabla^2+V_{\mathrm{eff}}[\rho]\big)\psi_n=\varepsilon_n\psi_n$ with $\rho=\sum_n f_n|\psi_n|^2$, solved by self-consistent field (SCF) iteration. Each SCF step requires the lowest $N\propto N_e$ eigenpairs of an updated Hamiltonian, giving $\mathcal{O}(N_e^3)$ cost; noncollinear magnetism and spin--orbit coupling raise the prefactor by a further $12$--$24\times$~\cite{Kodali2026SC}.

In the open-source code DFT-FE~\cite{DFTFE2022}, the driving engine behind the ACM Gordon Bell Prize in 2023~\cite{Das2023SC}, the equations are discretized with adaptive higher-order spectral finite elements (FE). These FE methods handle generic boundary conditions, converge systematically, and yield sparse operators whose action on trial vectors decomposes into cell-level batched GEMMs, well-suited to GPUs. Because the FE basis is non-orthogonal, one obtains a sparse generalized eigenproblem $\bH\boldsymbol{\psi}_i=\epsilon_i\bS\boldsymbol{\psi}_i$ with dimension $G\sim10^6$--$10^8$ and $N\sim10^2$--$10^5$ wanted eigenpairs. In finite-element discretized DFT, $\bS=\bM$ (the FE mass matrix) for norm-conserving pseudopotentials, while in the FE discretized projector-augmented wave (PAW) formalism $\bS=\bM+\bP\bDel_s\bP^{T}$. To this end, $\bS^{-1}$ can be written via the Woodbury identity in terms of $\bM^{-1}$~\cite{Ramakrishnan2026}, and since applying $\bS^{-1}$ exactly at every filter step is prohibitive, $\bM$ is replaced by a lumped diagonal $\bD$ (and the small Woodbury matrix by its block diagonal). With standard ChFSI, this approximate inverse keeps the residual at around $10^{-4}$, well above the $10^{-8}$ tolerance typically required; with R-ChFSI, the same cheap inverse yields residuals down to $\sim10^{-13}$~\cite{Kodali2026CPC}.

\subsection{Inexact matrix--vector multiplication for low-precision compute and communication}

Since the Chebyshev filter is tolerant to inexact matrix-vector products, the dominant kernel $\bA\bD^{-1}\bZ_k$ in  ~\eqref{eqn:rchsfi_recur} can be evaluated in reduced precision. The weighted residual blocks are stored in FP32 and the cell-level batched GEMMs run in FP32, or in TF32 on tensor-core/matrix-engine hardware (e.g., via oneMKL on Intel GPUs, hipblas on AMD GPUs or cuBLAS on NVIDIA GPUs);
only the residual $\bR$ and the eigenvalue recurrence $\bLam_k$ are kept in FP64, and the Rayleigh--Ritz step retains its existing mixed-precision FP64/FP32 strategy. Because the FE operator application is largely memory-bandwidth bound, halving the bytes streamed delivers speedups close to the $2\times$ data-volume bound on any architecture, independently of the FP64:FP32 peak ratio, with additional gains when TF32 matrix engines are used~\cite{Kodali2026CPC}.

The same tolerance extends to data movement over the HPC network: the nearest-neighbour ghost exchanges required by every operator application on a domain-decomposed FE mesh, which dominate at scale, can be sent in BF16, halving point-to-point volume relative to FP32~\cite{Kodali2026CPC}. Because BF16's 8-bit mantissa can increase SCF iteration counts for harder pseudopotentials, we further introduced fixed-rate block floating-point (BFP) compression for MPI messages~\cite{Kodali2026SC}: groups of four FP32 values share one 8-bit exponent and are stored as signed integer coefficients at 16, 12 or 10 bits per value ($4$--$6.4\times$ compression relative to FP64). At 16 bits per value, BFP carries nearly twice the significand bits of BF16. Neighbouring residual values have similar magnitudes, which suits a shared exponent, and encoding/decoding is fused into the GPU ghost-exchange kernels at negligible cost. Lossy compression is rarely viable in electronic-structure codes for quantum modeling of materials; here it is enabled by the robustness of R-ChFSI.

\subsection{Results}

Table~\ref{tab:mp7} summarizes representative gains. On DFT eigenproblems with up to 85.8 million DoFs and 13{,}500 eigenpairs, R-ChFSI with FP32, TF32, or TF32 compute plus BF16 communication (TF32B) reaches the $10^{-8}$ residual target for polynomial degrees $p\le 80$, matching FP64 accuracy, for both real symmetric ($\Gamma$-point) and complex Hermitian ($k$-point) problems~\cite{Kodali2026CPC}. At higher degrees ($p\ge100$) the accumulated filtering error can exceed the Chebyshev gap, consistent with the theory. For fully relativistic noncollinear DFT, BFP-compressed communication accelerates filtering by up to $3.4\times$ on Aurora and Frontier and halves the total SCF solve time, with energy differences below $2\times10^{-8}$~Ha/atom; combined with a band-partitioning strategy that raises filtering strong-scaling efficiency from 48\% to 98\% on Aurora, this enabled a 78{,}988-electron twisted MoSe$_2$ bilayer on 9{,}600 GPUs at under 7 minutes per SCF iteration~\cite{Kodali2026SC}.

\begin{table}[h]
  \caption{Representative gains from R-ChFSI-enabled low-precision computation and communication.}
\vspace{1ex}
\centering
\footnotesize
\begin{tabular}{@{} p{.33\linewidth} p{2.95cm} p{.4\linewidth} @{}}
\toprule
System & Hardware & Speedup over FP64 R-ChFSI (accuracy preserved)\\
\midrule
DFT benchmarks, up to 85.8M DoFs, 13{,}500 eigenpairs~\cite{Kodali2026CPC} & Aurora (Intel GPU Max) & Filtering: TF32 up to $1.8\times$ (real) / $2.3\times$ (complex); TF32B up to $2.6\times$ / $2.7\times$. Full eigensolve: up to $2.0\times$ / $2.1\times$\\[2pt]
Te on WS$_2$ (PAW), 10{,}000 $e^-$, 6M DoFs, 120 GPUs & Frontier / Aurora / Polaris & Filtering, FP32/TF32: $1.75\times$ / $1.87\times$ / $2.05\times$; with overlap + BF16 communication: $3.2\times$ / $2.7\times$ / $2.9\times$\\[2pt]
Twisted Fe$_3$GeTe$_2$ (NC-SOC), 11{,}468 $e^-$, 3{,}072 GPUs~\cite{Kodali2026SC} & Aurora & TF32 + BFP12: total SCF solve $2873\,\mathrm{s}\to1420\,\mathrm{s}$ ($2.0\times$), $\Delta E=3.4\times10^{-9}$~Ha/atom\\[2pt]
Twisted MoSe$_2$ (NC-SOC), 78{,}988 $e^-$, 9{,}600 GPUs~\cite{Kodali2026SC} & Aurora & Filtering $275\,\mathrm{s}\to97\,\mathrm{s}$ ($2.85\times$); per-SCF $628\,\mathrm{s}\to403\,\mathrm{s}$ ($1.56\times$)\\
\bottomrule
\end{tabular}
\label{tab:mp7}
\end{table}

\subsection{Wider implications}

The central lesson is algorithmic: \emph{precision tolerance can be designed into a method; this is different from widely adopted FP64 emulation}. Reformulating a recurrence, so that inexact operations act on a residual, makes the error from low precision, approximate operators or lossy communication proportional to the eigenproblem residual. Thus, the error vanishes as the iteration converges. R-ChFSI needs only operator and overlap actions, a residual and a Rayleigh--Ritz step, so it is largely basis-independent and transferable to finite-difference, wavelet and plane-wave codes and to other evolving-subspace problems (structural dynamics, flow stability, subspace tracking, matrix completion). It unifies approximate inverses, reduced-precision arithmetic and compressed communication into one composable design space, and reduces reliance on FP64 throughput.

Open challenges remain. As filtering accelerates, the cubic-scaling Rayleigh--Ritz step becomes the bottleneck for the largest systems, motivating mixed-precision or Ozaki-scheme-emulated dense linear algebra there. Residual-guided adaptive choice of precision and compression rate, emerging formats (FP8, microscaling), and a sharper understanding of the interplay between polynomial degree and precision are natural next steps toward precision-aware eigensolvers for accurate, scalable quantum simulations.

\section{Using numerical profiling to determine where mixed precision is usable in multiphase flow simulations}
\authoraffil{Akash Dhruv}{Argonne National Laboratory, USA}

\subsection{Motivation}

Modern HPC platforms provide disproportionately large throughput for low-precision arithmetic, while double-precision capacity grows slowly or plateaus. FP8 can deliver up to $18\times$ the throughput of FP64 on current accelerators, with FP16/BF16 following behind, yet scientific codes remain almost entirely in FP64. Naively replacing \texttt{double} with lower-precision types breaks simulations, and there is no general theory for reducing precision in nonlinear PDEs. The question we address is therefore which parts of a simulation are safe to run at lower precision.

The difficulty is most acute for nonlinear multiphysics. Linear algebra has rigorous mixed-precision theory, including iterative refinement, backward stability, and mixed-precision GEMM, but nonlinear multiphysics codes couple errors across modules and time steps through adaptive mesh refinement, stiff ODEs, and shocks. Scientific intuition is not always sufficient to locate where precision can be reduced. What is needed is an interactive tool that lets domain scientists truncate selected regions of a running application, observe the effect on solution quality, and make cost-benefit decisions without modifying source code.

\subsection{RAPTOR: a numerical profiling tool}

RAPTOR (Practical Numerical Profiling of Scientific Applications)~\cite{hoerold2025raptor} provides this capability, and the design and overhead characteristics of its two modes are detailed in that work. It transparently replaces FP64 operations through an LLVM pass combined with MPFR, in any code region, for C/C++/Fortran applications running on CPUs and GPUs with OpenMP and MPI. Rather than extracting kernels, it profiles the full application: it supports time-varying precision at arbitrary formats, offers scoped and granular truncation, and tracks errors through shadow variables. The project is open source (\url{https://github.com/RIKEN-RCCS/RAPTOR}).

RAPTOR operates in two modes, described in~\cite{hoerold2025raptor}. In Mem-Mode, MPFR state is persisted and a shadow FP64 variable tracks cumulative error, which pinpoints sensitive locations and also supports increasing precision where needed. In Op-Mode, each floating-point operation is truncated individually with minimal annotation; the overhead scales with the fraction of operations truncated, reaching up to $36\times$ at 86\% truncation, primarily when emulating arbitrary precision with MPFR.

\subsection{Application: incompressible multiphase flows with AMR}

We apply RAPTOR to an incompressible multiphase solver in Flash-X. The solver uses a fractional-step projection method in which pressure is obtained from a domain-wide multigrid Poisson solve (AMReX), a sharp-interface ghost-fluid method (GFM) imposes exact jump conditions at the liquid--gas boundary, and the interface is tracked by a level-set function $\phi$. Advection uses a Weighted Essentially Non-Oscillatory (WENO) scheme and diffusion uses central finite differences. Octree AMR (adaptive mesh refinement) concentrates resolution near $\phi=0$, where the interface lives. Because every component affects this region, precision reduction is nontrivial. Our working hypothesis is that AMR-selective truncation preserves the bubble interface topology.

\subsection{Experimental results}

\subsubsection{Rising bubble at high Reynolds number}

We consider a rising-bubble configuration at Reynolds number $\mathrm{Re}=3500$, an inertia-dominated regime. WENO advection and diffusion are truncated either globally (M-0) or selectively on the finest two AMR levels, which are kept at full precision. We examine the interface topology $\phi=0$ at $t=3.1$--$4.0$. Global 4-bit truncation distorts the bubble shape and satellite splitting, whereas 12-bit AMR-selective truncation preserves deformation and break-up dynamics. The hypothesis is therefore confirmed.

\begin{figure}[t]
\centering
\includegraphics[width=0.9\linewidth]{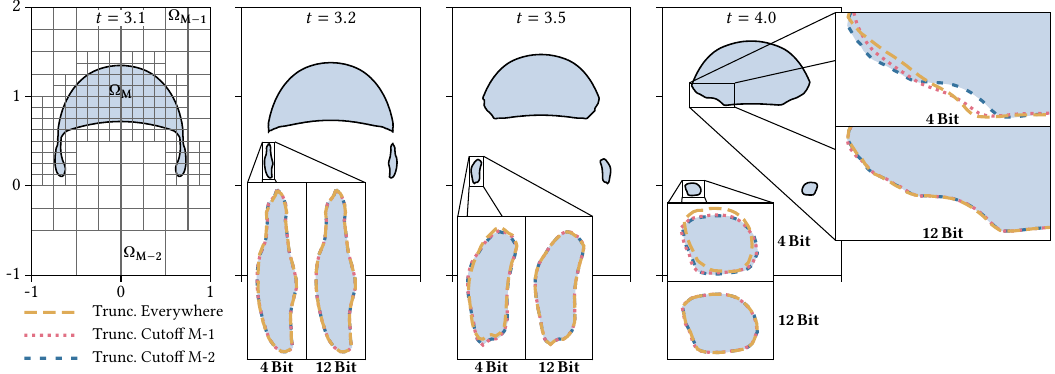}
\caption{Rising bubble at $\mathrm{Re}=3500$: global (M-0) vs.\ AMR-selective truncation of WENO advection and diffusion; $\phi=0$ interface topology at $t=3.1$--$4.0$.}
\label{fig:dhruv-rising-bubble}
\end{figure}
\begin{figure}[t]
\centering
\includegraphics[width=0.65\linewidth]{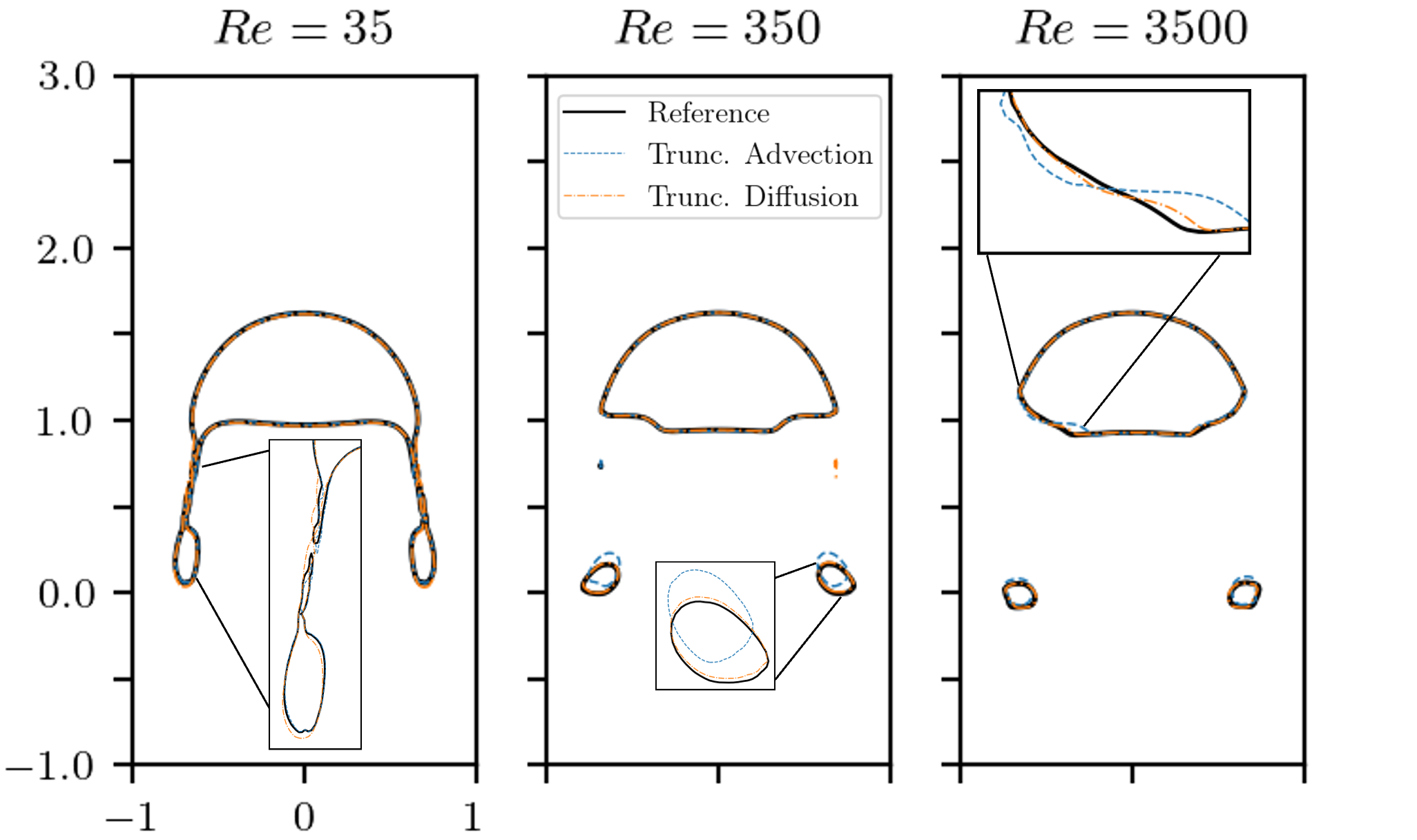}
\caption{Truncated advection (blue dashed) vs.\ diffusion (orange dashed) at $\mathrm{Re}=35,350,3500$; insets show $\phi=0$ deviation from the reference (black).}
\label{fig:dhruv-adv-diff}
\end{figure}
\begin{figure}[t]
\centering
\includegraphics[width=0.85\linewidth]{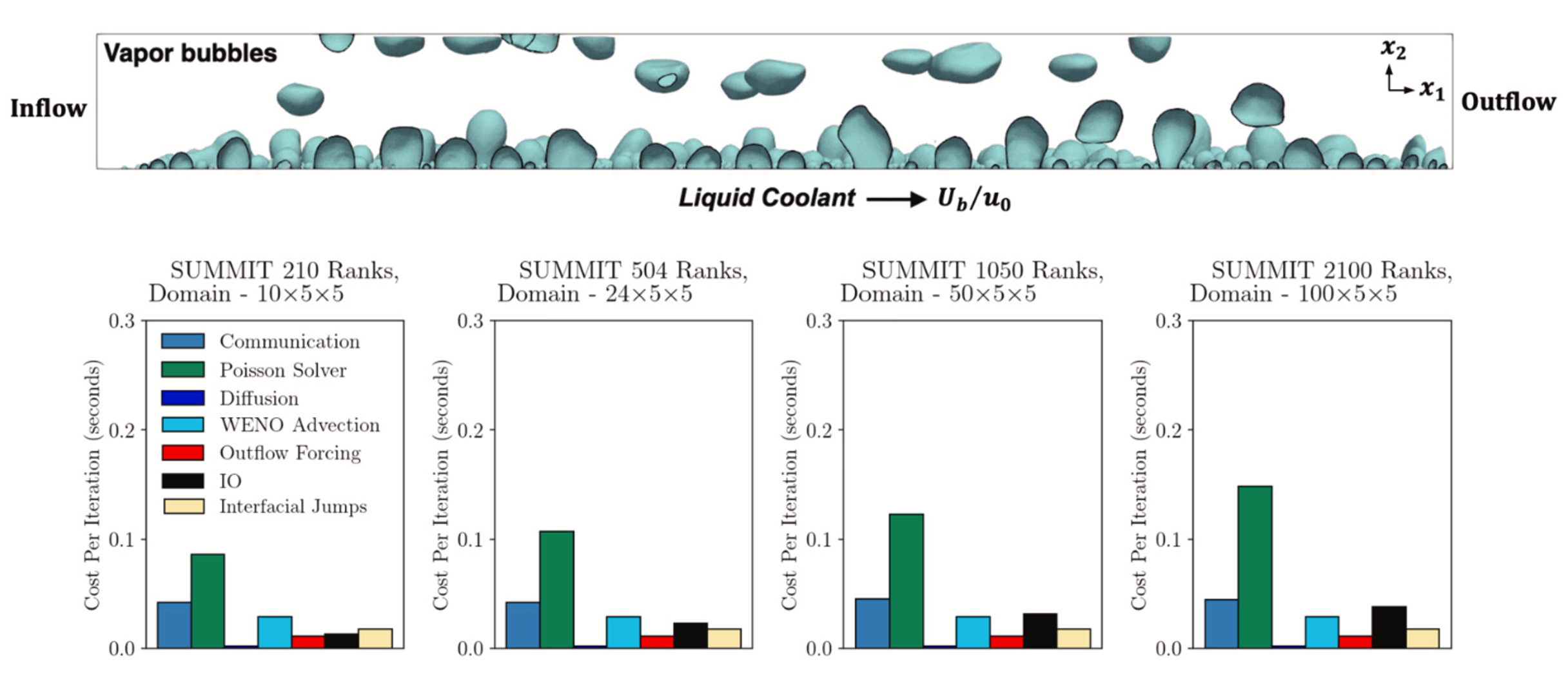}
\caption{Cost breakdown across solver components at four concurrency levels for flow-boiling on SUMMIT.}
\label{fig:dhruv-performance}
\end{figure}

\subsubsection{Advection versus diffusion}

One might expect diffusion to dominate precision sensitivity at low Reynolds number, where the bubble stretches more. In our experiments, however, truncating advection degrades $\phi=0$ more adversely than truncating diffusion. We attribute this to the larger stencil of the fifth-order WENO scheme relative to the second-order central difference used for diffusion. The multigrid Poisson solver, which couples the full domain, is the next candidate for study and may impose its own precision floor.

\subsubsection{Multigrid Poisson solver and performance}

The multigrid Poisson solve accounts for 50--70\% of total cost in flow-boiling simulations on SUMMIT (210--2100 MPI ranks). Because it couples the entire domain, its precision behavior is critical to any end-to-end reduction in precision.

We identify several sources of sensitivity. The variable-coefficient operator has density ratios $\rho_l/\rho_g\sim 10^3$ that shift the precision floor on each AMR level. AMR flux registers require coarse and fine boundary fluxes to agree, so a reduced-precision coarse solve injects $O(h_c^2)$ errors directly into the FP64 fine-grid residual. V-cycle convergence, with residual $r^{(k)}=f-\nabla\cdot\left(\frac{1}{\rho}\nabla P^{(k)}\right)$, is governed by bottom-solver precision through the rate $\|r^{(k+1)}\|/\|r^{(k)}\|$. Finally, global pressure coupling means that incompressibility broadcasts errors across the full domain, so savings on coarse levels must not corrupt the fine-grid solution.
\[
\nabla\cdot\!\left(\frac{1}{\rho}\nabla P\right)=f
\]

\subsection{Conclusions and outlook}

Our experiments show that AMR-selective truncation at 12 bits preserves the bubble topology, provided the finest levels near $\phi=0$ remain in FP64. WENO advection, by virtue of its larger stencil, sets the precision floor rather than the flow regime. Codes that remain entirely in FP64 forfeit most of the performance available on current accelerators and may face larger penalties as hardware evolves. Empirical profiling thus reveals sensitivities that intuition alone does not capture.

We have begun to close this loop in practice. Starting from a RAPTOR-instrumented bubble solver, we seed a native low-precision implementation of the advection kernel and use evolutionary search to improve it against an error metric measured against an FP64 shadow, with each candidate audited for the absence of 64-bit floating point and verified before it is accepted. The search runs inside a lab-notebook workflow in which the scientist defines the objective and signs off each stage, so that AI-assisted optimization remains a controlled, reproducible part of the development process rather than an unchecked automation. Extending this approach from a single kernel to a full solver, and coupling it with the error landscape from profiling, remains work in progress.

\FloatBarrier

\section{Leaving the FP64 Garden of Eden: A survival guide for GPU MxP}
\authoraffil{Jens Glaser}{Oak Ridge National Laboratory, USA}

Frontier is the first exascale supercomputer \cite{frontier}, currently in use at Oak Ridge National Laboratory. When the Frontier early-delivery system, {\em Crusher}, was deployed at the Laboratory in late 2021/early 2022, we tested its performance in fine-tuning chemical language models at half precision. Surprisingly, loss curves for models trained using the FP16 the data type in PyTorch saturated earlier than their Summit counter parts. Frontier uses MI250X (AMD CDNA2 architecture) GPUs, Summit used V100 (NVIDIA Volta architecture) GPUs. In following up with the manufacturer, we traced back the MI250X convergence failure to a missing denormal handling in the devices' matrix fused multiply-add (MFMA) instructions {\tt v\_mfma\_f16}, which restricts the usable number scale to matrix elements of absolute magnitude larger than $2^{-16}=1.5\times 10^{-5}$. This restriction led to zero or wrong elements in the backward pass during training, rendering the trained models unusable or underperforming. The limitation does not affect BF16 training, and was documented in the Frontier user guide \cite{frontieruserguide}. Since Frontier also runs many traditional non-ML/AI workloads, we here investigate how the denormal flush affects scientific codes which {\em leave the FP64 Garden of Eden} and which rely on mixed precision to accelerate linear solves.

Specifically, we compare the half-precision (FP16) matrix multiply of rocBLAS on the AMD Instinct MI250X (Frontier) and MI355X (Lux) GPUs and measure its effect on a GMRES solve preconditioned with an FP16-accelerated LU factorization, the HPL-MxP recipe \cite{hplmxp}. The MI250X treats every FP16 subnormal input as zero; the MI355X honors them, as IEEE~754 arithmetic requires. For the HPL-MxP matrix the difference costs one iteration. 
For symmetric positive definite matrices with small norm, for example because of the units they are expressed in, which are scaled unevenly across rows and columns, or which are moderately ill-conditioned it costs between a factor of five in iterations and convergence altogether.

\subsection{The defect}

FP16 has normal numbers down to $2^{-14}\approx 6.1\times10^{-5}$ and subnormal numbers down to $2^{-24}$. The CDNA2 instruction set of the MI200 series documents that its packed FP16 dot-product instructions flush subnormals to zero~\cite{cdna2}. We probe the consequence at the library level with \texttt{rocblas\_gemm\_ex}, called through CuPy~14.2.0 with FP16 inputs and FP32 output, which is the trailing update of HPL-MxP~\cite{hplmxp}. With $A_{ij}=2^{-16}$ and $B_{ij}=2^{4}$ every product is a normal number and the exact result is $n\,2^{-12}$.

On the MI250X (ROCm~7.0.2) the result is exactly zero for all power of-two sizes from $n=32$ to $4096$. The same holds when the subnormals are in $B$, and a magnitude scan places the cutoff between $2^{-14}$ and $2^{-15}$: entries below the smallest normal number do not contribute. Small problems ($n\le 17$ in our probe) take a different code path and are correct. Setting \texttt{ROCBLAS\_INTERNAL\_FP16\_ALT\_IMPL=1} repairs the
variant with FP16 output but leaves the FP32-output variant unchanged. On the MI355X (ROCm~7.2.4) the result is correct at every size from $n=1$ to $4096$, with and without the environment variable.

The flush enlarges the error of a small entry by up to $2^{11}$: IEEE rounding perturbs a subnormal by at most $2^{-25}$, whereas the flush perturbs it by its full value, up to $2^{-14}$.

\subsection{Method}

We factor $A=LU$ without pivoting in FP32 by recursive bisection. The Schur complement $A_{22}-L_{21}U_{12}$ is evaluated with $L_{21}$ and $U_{12}$ rounded to FP16, and the factors precondition FP64 GMRES(50) from the right with FP32 triangular solves, a variant of GMRES-based iterative refinement~\cite{carson}. We count the iterations until the HPL-MxP scaled residual $R=\|Ax-b\|_\infty/\bigl(\epsilon\,n\ (\|A\|_\infty\|x\|_\infty+\|b\|_\infty)\bigr)$ of the true residual falls below 16, with at most 200 iterations.

Each matrix is solved with four versions of the trailing update on the same GPU: the vendor kernel, FP16-rounded inputs multiplied in FP32 (the result of an IEEE-conforming kernel), the same with subnormal inputs set to zero, and FP32 inputs. Two storage conventions are covered: $L$ with a unit diagonal, as in HPL-MxP, and a symmetric split in which both factors carry $\sqrt{|D|}$. The matrices are generated on the CPU from fixed seeds, so the two machines solve identical problems. In total 14\,964 solves ran on eight GPUs of one node per machine.

The test matrices are $Q\Sigma Q^{T}$ with Haar-distributed $Q$, $n=1024$ and a prescribed spectrum, for which LU without pivoting is stable, and the diagonally dominant HPL-MxP matrix with $n$ up to 16\,384. General nonsymmetric matrices with prescribed singular values fail to converge with the unpivoted FP16 factorization in every variant, including the IEEE emulation, and therefore cannot isolate the defect.

\subsection{Results}

\begin{figure*}[t]
\centering
\includegraphics[width=\textwidth]{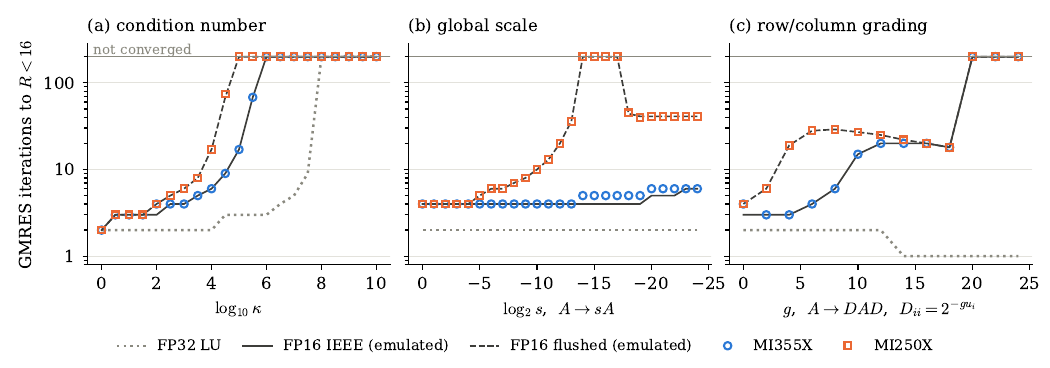}
\caption{Median GMRES iterations to $R<16$ for symmetric positive definite matrices with geometrically distributed singular values, $n=1024$. (a)~Condition number $\kappa$, five seeds, unit-diagonal $L$. (b)~Matrix multiplied by $s$, $\kappa=100$, three seeds, symmetric $\sqrt{|D|}$ split. (c)~Rows and columns scaled by $2^{-g u_i}$ with $u_i$ uniform in $[0,1]$, $\kappa=100$, three seeds, unit-diagonal $L$. Lines are the two emulations and the FP32 factorization, symbols the rocBLAS kernel on each GPU.}
\label{fig}
\end{figure*}

\begin{table}[h]
\centering
\caption{HPL-MxP matrix with unit-diagonal $L$: fraction of subnormal entries in
the FP16 copy of $L_{21}$, relative error $\|A-LU\|_\infty/\|A\|_\infty$ and
iterations to $R<16$ (two seeds).}
\label{tab}
\setlength{\tabcolsep}{3.5pt}\begin{tabular}{@{}rrcccc@{}}
\\
\toprule
 & & \multicolumn{2}{c}{LU error} & \multicolumn{2}{c}{iterations}\\
\cmidrule(lr){3-4}\cmidrule(l){5-6}
$n$ & subn. & MI355X & MI250X & MI355X & MI250X\\
\midrule
1024   &  3\%  & $2.0\times10^{-6}$ & $4.9\times10^{-5}$ & 2 & 3\\
2048   &  6\%  & $1.4\times10^{-6}$ & $8.8\times10^{-5}$ & 2 & 3\\
4096   & 13\%  & $1.0\times10^{-6}$ & $1.6\times10^{-4}$ & 2 & 3\\
8192   & 25\%  & $8.1\times10^{-7}$ & $3.1\times10^{-4}$ & 2 & 3\\
16384  & 50\%  & $6.6\times10^{-7}$ & $6.1\times10^{-4}$ & 2 & 3\\
\bottomrule
\end{tabular}
\end{table}

The two GPUs separate along the two emulations (Fig.~\ref{fig}). Over the 1047 different condition-number cases, the MI355X agrees with the IEEE emulation to within two iterations in 95\% of the cases in which both converge, and the MI250X returns the iteration count of the subnormal flush emulation in 93\%. The 50 MI250X solves repeated with \texttt{ROCBLAS\_INTERNAL\_FP16\_ALT\_IMPL=1} reproduce the LU error of the default setting.

\emph{Conditioning.} With unit-diagonal $L$ the two GPUs agree up to
$\kappa=10^{2}$ and then diverge (Fig.~\ref{fig}a): at $\kappa=10^{4}$ the MI355X needs 6 iterations and the MI250X 17, at $10^{4.5}$ it is 9 against 74, and at $10^{5}$ the MI355X converges in 17 iterations while the MI250X does not converge. The MI250X therefore loses about one decade of usable condition number. The symmetric split keeps more entries normal and reduces the gap: one iteration up to $\kappa=10^{4.5}$, and 22 against 27 at $10^{5}$.

\emph{Scale.} An IEEE FP16 factorization with the symmetric split is nearly scale invariant: the MI355X needs 4 to 6 iterations for every $s$ from $1$ to $2^{-24}$ (Fig.~\ref{fig}b). On the MI250X the count rises from 4 to 20 at $s=2^{-12}$, where 22\% of the operands are subnormal, and the solve does not converge for $s$ between $2^{-14}$ and $2^{-17}$. For smaller $s$ all operands are flushed, the trailing updates vanish and the count settles at 41.

\emph{Grading.} Scaling rows and columns over a range of $2^{4}$ raises the MI250X count from 4 to 19 while the MI355X stays at 3 (Fig.~\ref{fig}c). The IEEE factorization holds up to a range of about $2^{8}$ and reaches the level of the flushed one at $2^{16}$.

\emph{HPL-MxP.} The benchmark matrix has $|L_{ij}|\lesssim 2/n$, so that half of $L_{21}$ is subnormal at $n=16\,384$. The LU error on the MI250X is then 900 times that on the MI355X and doubles with $n$, but the matrix is so strongly diagonally dominant that the solve takes 3 iterations instead of 2 (Table~\ref{tab}). With the symmetric split fewer than 1\% of the operands are subnormal and both GPUs take 2 iterations. Benchmark-scale problems ($n\sim10^{7}$) were not run.

\subsection{Conclusion}

The MI355X can be used for FP16-accelerated factorizations as an IEEE device. On the MI250X the usable dynamic range of the FP16 operands ends at $2^{-14}$ instead of $2^{-24}$, and \texttt{ROCBLAS\_INTERNAL\_FP16\_ALT\_IMPL} does not restore it for the FP32-output kernel. HPL-MxP hides the defect because its matrix needs almost no preconditioner. To {\em survive under GPU mixed precision}, a solver for matrices in physical units or with graded entries has to equilibrate so that the scaled factors stay above $6.1\times10^{-5}$, or keep the trailing update in FP32 on this hardware.

\medskip\noindent\textbf{Reproducibility note.}
The code can be found at \url{code.ornl.gov/xvg/gmres_cupy}, with
relevant files \textsf{denormal\_probe.py} and
\textsf{sweep.py} and \textsf{compare.py} in the \textsf{gmres\_cupy}
repository, and raw results in \textsf{results/}.

\FloatBarrier

\section{Conclusions and Future Outlook}

A few of the latest ideas in mixed and adaptive precision for numerical methods were presented at the workshop.
We hope this montage shows that this is a very active field of research
that will eventually lead to a much more efficient and also robust
system of numerical techniques that will enable the scientific community
to make the best use of modern AI-oriented processors.

Apart from the speakers' individual talks, a few cross-cutting ideas and statements emerged from the panel discussion.
\begin{itemize}

\item Both FP64 and mixed precision are here to stay.
    While several speakers agreed that FP64 is important for science, it was also stated that its importance for science is case-dependent.

\item ``Ramageddon''.
The schemes which use more memory are of limited use in a world where
the memory hardware modules are getting increasingly expensive. This was
primarily mentioned in reference to the fact that existing Ozaki scheme
implementations utilize significantly more memory than traditional
DGEMM. Work by vendors and others is under way to reduce this overhead, as mentioned
during one of the talks (section \ref{sec:bayraktar}). But this also applies to other methods where
a low precision copy of data needs to be stored in addition to the
original high precision copy.

\item Non-dimensionalization and scaling factors in scientific applications are needed to take advantage of mixed precision while getting reliable answers.

\item It was broadly agreed upon that benchmarking needs to evolve in
the era of mixed precision.
We likely need a suite of benchmarks that reflects applications better and address both performance and accuracy.
However, one issue is that there is not yet an accepted way of doing mixed precision for nearly any application.
Moreover, it is difficult to design benchmarks that reflect real applications because of the diversity of applications.
It is therefore not currently clear how to modernize benchmarks.
Ongoing efforts to stress-test or `grade' Basic Linear Algebra Subprograms (BLAS) implementations (section \ref{sec:piotr}) are perhaps part of the solution.

\end{itemize}

The following are areas where we see research opportunities to improve the state of practice.

\begin{enumerate}

    \item Memory-efficient algorithms. We need mixed precision algorithms that need at most only modestly more memory than existing algorithms that use only FP64.

    \item Benchmarking. We need to evolve new criteria and standards for measuring a computing system's performance for scientific computing.

    \item Software tooling. Convenient and efficient tools and workflows are needed that can expose parts of a code that can utilize low precision without impacting the accuracy of the answer.

    \item Standardization of low precision formats including behaviors such as subnormal handling.

\end{enumerate}

\FloatBarrier

\clearpage

\appendix

\section{Appendix: Workshop schedule}

The workshop was held on May 25, 2026 co-located with the International
Parallel and Distributed Processing Symposium (IPDPS) and took place at
the Marriott on Canal Street in New Orleans, LA, USA.

\noindent
\begin{table}[h]
\renewcommand{\arraystretch}{1.2}
\centering
    \begin{tabularx}{\textwidth}{>{\hsize=.15\hsize}XX>{\hsize=.15\hsize}X}
    \toprule
    Time & Event & Person(s) \\
    \midrule
    8:30 am & Introduction & \\
    8:35 am & Invited talk 1: Mixed Precision Math Unlocks Accelerated Computing & Piotr Luszczek \\
    8:51 am & Invited talk 2: Right Precision, Right Place: Rethinking HPC Applications with Adaptive Mixed Precision & Hatem Ltaief \\
    9:07 am & Invited talk 3: Ozaki Schemes and Applications to Numerical Linear Algebra: Benchmark Results & Katsuhisa Ozaki \\
    9:23 am & Invited talk 4: Dispelling Many of the Perceived Challenges in Adopting the Ozaki Scheme in Scientific Computing & Harun Bayraktar \\
    9:39 am & Invited talk 5: Inexact yet Accurate: Unlocking low precision for efficient quantum modelling of materials at scale & Phani Motamarri \\
    9:55 am & Invited talk 6: Using Numerical Profiling to Determine Where Mixed Precision is Usable in Multiphase Flow Simulations & Akash Dhruv \\
    10:11 am & Coffee break & \\
    10:30 am & Invited talk 7: Leaving the FP64 Garden of Eden: A Survival Guide to GPU Mixed Precision & Jens Glaser \\
    10:46 am & Invited talk 8: Do We Need FP64 for Supercomputing? What can we do if we don’t have it? & Al Geist\\
    11:05 am & Panel discussion & Invited speakers \\
    11:50 am & Audience questions & \\
    11:55 am & Conclusion & \\
    \bottomrule
    \end{tabularx}
\end{table}

\FloatBarrier
\clearpage

\printbibliography

@misc{Uchino2025GEMMul8,
  author       = {Yuki Uchino},
  title        = {{GEMMul8}: {GEMM} Emulation Using {INT8} Matrix Engines
                  Based on the {Ozaki Scheme II}},
  year         = {2025},
  howpublished = {R-CCS GitHub Repository},
  url          = {https://github.com/RIKEN-RCCS/GEMMul8}
}

@article{Ozaki2026SchemeII,
  author  = {Katsuhisa Ozaki and Yuki Uchino and Toshiyuki Imamura},
  title   = {Ozaki Scheme II: A {GEMM}-Oriented Emulation of
             Floating-Point Matrix Multiplication Using an Integer
             Modular Technique},
  journal = {The International Journal of High Performance Computing Applications},
  year    = {2026},
  doi     = {10.1177/10943420261467787},
  url     = {https://doi.org/10.1177/10943420261467787},
  note    = {OnlineFirst}
}

@article{ozaki2012,
  author  = {Ozaki, Katsuhisa and Ogita, Takeshi and Oishi, Shin'ichi and Rump, Siegfried M.},
  title   = {Error-free transformations of matrix multiplication by using fast routines of matrix multiplication and its applications},
  journal = {Numerical Algorithms},
  volume  = {59},
  number  = {1},
  pages   = {95--118},
  year    = {2012},
  doi     = {10.1007/s11075-011-9478-1}
}

@article{ootomo2024,
  author  = {Ootomo, Hiroyuki and Ozaki, Katsuhisa and Yokota, Rio},
  title   = {{DGEMM} on integer matrix multiplication unit},
  journal = {The International Journal of High Performance Computing Applications},
  volume  = {38},
  number  = {4},
  pages   = {297--313},
  year    = {2024},
  doi     = {10.1177/10943420241239588}
}

@misc{cublasdocs,
  author       = {{NVIDIA Corporation}},
  title        = {{cuBLAS} Library Documentation: Floating Point Emulation},
  howpublished = {\url{https://docs.nvidia.com/cuda/cublas/}},
  year         = {2026},
  note         = {Accessed October 2026}
}

@misc{cublasblog,
  author       = {{NVIDIA Corporation}},
  title        = {Unlocking Tensor Core Performance with Floating Point Emulation in {cuBLAS}},
  howpublished = {NVIDIA Technical Blog, \url{https://developer.nvidia.com/blog/unlocking-tensor-core-performance-with-floating-point-emulation-in-cublas/}},
  year         = {2025}
}

@misc{demmel2026grading,
  author        = {Demmel, James and Henry, Greg and Kozachenko, Igor and Langou, Julien and Li, Xiaoye Sherry and Riedy, Jason and Vanover, Jackson},
  title         = {How to grade the accuracy of the {BLAS}},
  year          = {2026},
  eprint        = {2609.12307},
  archivePrefix = {arXiv},
  primaryClass  = {math.NA},
  note          = {arXiv:2609.12307}
}

@inproceedings{schwarz2026ozaki,
  author    = {Schwarz, Angelika and Anders, Anton and Brower, Cole and Bayraktar, Harun and Gunnels, John and Clark, Kate and Xu, RuQing G. and Rodriguez, Samuel and Cayrols, Sebastien and Tabaszewski, Pawe{\l} and Podlozhnyuk, Victor},
  title     = {Guaranteed {DGEMM} accuracy while using reduced precision tensor cores through extensions of the {Ozaki} scheme},
  booktitle = {Proceedings of the Supercomputing Asia and International Conference on High Performance Computing in Asia Pacific Region (SCA/HPC Asia 2026)},
  publisher = {ACM},
  year      = {2026}
}

@misc{ieee754-2019,
  author       = {{IEEE}},
  title        = {{IEEE} Standard for Floating-Point Arithmetic},
  howpublished = {IEEE Std 754-2019 (Revision of IEEE Std 754-2008)},
  year         = {2019},
  doi          = {10.1109/IEEESTD.2019.8766229}
}

@inproceedings{hoerold2025raptor,
  author    = {Hoerold, F. and Ivanov, I. and Dhruv, A. and Moses, W. and Dubey, A. and Wahib, M. and Domke, J.},
  title     = {RAPTOR: Practical Numerical Profiling of Scientific Applications},
  booktitle = {Proceedings of SC'25},
  publisher = {ACM},
  year      = {2025},
  doi       = {10.1145/3712285.3759810}
}

@article{higham2022mixed,
  author  = {Higham, Nicholas J. and Mary, Theo},
  title   = {Mixed Precision Algorithms in Numerical Linear Algebra},
  journal = {Acta Numerica},
  volume  = {31},
  pages   = {347--414},
  year    = {2022},
  doi     = {10.1017/S0962492922000022}
}

@inproceedings{doucet2019mixed,
  author    = {Doucet, Nicolas and Ltaief, Hatem and
               Gratadour, Damien and Keyes, David E.},
  title     = {Mixed-Precision Tomographic Reconstructor
               Computations on Hardware Accelerators},
  booktitle = {Proceedings of the 2019 IEEE/ACM 9th Workshop
               on Irregular Applications: Architectures and
               Algorithms (IA3)},
  year      = {2019},
  doi       = {10.1109/IA349570.2019.00011}
}

@article{parsec_ecp,
author = {Aurelien Bouteiller and Thomas Herault and Qinglei Cao and Joseph Schuchart and George Bosilca},
title ={PaRSEC: Scalability, flexibility, and hybrid architecture support for task-based applications in ECP},
journal = {The International Journal of High Performance Computing Applications},
volume = {39},
number = {1},
pages = {147-166},
year = {2025},
doi = {10.1177/10943420241290520}
}

@article{abdulah2022geostatistics,
  author  = {Abdulah, Sameh and Cao, Qinglei and Pei, Yu and
             Bosilca, George and Dongarra, Jack and Genton,
             Marc G. and Keyes, David E. and Ltaief, Hatem
             and Sun, Ying},
  title   = {Accelerating Geostatistical Modeling and Prediction
             With Mixed-Precision Computations: A High-Productivity
             Approach With PaRSEC},
  journal = {IEEE Transactions on Parallel and Distributed Systems},
  volume  = {33},
  number  = {4},
  pages   = {964--976},
  year    = {2022},
  doi     = {10.1109/TPDS.2021.3084071}
}

@article{abdurakhmanov2026mx,
  author  = {Abdurakhmanov, Abdurauf and Mary, Theo and
             Ltaief, Hatem and Keyes, David E. and Fahmy,
             Suhaib A.},
  title   = {Error-Controlled Mixed-Precision Cholesky
             Factorization with MX Microscaling Formats},
  journal = {ACM Transactions on Mathematical Software},
  year    = {2026},
  doi     = {10.1145/3857919}
}

@misc{cdna2,
  author       = {{Advanced Micro Devices, Inc.}},
  title        = {{AMD} {I}nstinct {MI200} {CDNA2} Instruction Set Architecture: Reference Guide},
  howpublished = {\url{https://www.amd.com/system/files/TechDocs/instinct-mi200-cdna2-instruction-set-architecture.pdf}},
  note         = {Year and revision not verified}
}

@misc{frontieruserguide,
author = {{Oak Ridge Leadership Computing Facility}},
title        = {Frontier User Guide},
howpublished = {\url{https://docs.olcf.ornl.gov/systems/frontier_user_guide.html\#things-to-remember-when-programming-for-amd-gpus}},
note         = {2022}
}

@inproceedings{hplmxp,
  author    = {Luszczek, Piotr and Tsai, Yaohung and Lindquist, Neil and Anzt, Hartwig and Dongarra, Jack},
  title     = {Scalable Data Generation for Evaluating Mixed-Precision Solvers},
  booktitle = {2020 IEEE High Performance Extreme Computing Conference (HPEC)},
  publisher = {IEEE},
  year      = {2020},
  month     = sep,
  pages     = {1--6},
  doi       = {10.1109/HPEC43674.2020.9286145}
}

@article{carson,
author  = {Carson, Erin and Higham, Nicholas J.},
title   = {Accelerating the Solution of Linear Systems by Iterative Refinement in Three Precisions},
journal = {SIAM Journal on Scientific Computing},
volume  = 40,
number  = 2,
pages   = {A817--A847},
year    = 2018,
doi     = {10.1137/17M1140819}
}

@article{Kodali2026CPC,
  author  = {Kodali, Nikhil and Ramakrishnan, Kartick and Motamarri, Phani},
  title   = {Residual-based {C}hebyshev filtered subspace iteration for {H}ermitian eigenvalue problems tolerant to inexact matrix-vector products},
  journal = {Computer Physics Communications},
  volume  = {327},
  pages   = {110239},
  year    = {2026},
  doi     = {10.1016/j.cpc.2026.110239}
}

@inproceedings{Kodali2026SC,
  author    = {Kodali, Nikhil and Panigrahi, Gourab and Gupta, Nishant and Gourishanker, Sundaresan and Ramakrishnan, Kartick and Panch, Rudra and Das, Sambit and Rao, Vishwas and Motamarri, Phani},
  title     = {Towards Exascale Fully Relativistic Pseudopotential Density Functional Theory Calculations with Mixed-Precision Computation and Compressed Communication Using Residual-Based Subspace Iteration},
  booktitle = {Proceedings of the International Conference for High Performance Computing, Networking, Storage and Analysis (SC26)},
  address   = {Chicago, IL, USA},
  pages     = {1519--1533},
  publisher = {IEEE},
  year      = {2026},
  doi ={10.1109/SC51908.2026.00096}
}

@misc{Ramakrishnan2026,
  author        = {Ramakrishnan, Kartick and Motamarri, Phani},
  title         = {Accelerating finite-element based projector-augmented wave density functional theory calculations with scalable {GPU}-centric computational methods},
  year          = {2026},
  doi           = {10.1021/acs.jctc.6c00838}
}

@article{DFTFE2022,
  author  = {Das, Sambit and Motamarri, Phani and Subramanian, Vishal and Rogers, David M. and Gavini, Vikram},
  title   = {{DFT-FE} 1.0: A massively parallel hybrid {CPU-GPU} density functional theory code using finite-element discretization},
  journal = {Computer Physics Communications},
  volume  = {280},
  pages   = {108473},
  year    = {2022},
  doi     = {10.1016/j.cpc.2022.108473}
}

@inproceedings{Das2023SC,
  author    = {Das, Sambit and Kanungo, Bikash and Subramanian, Vishal and Panigrahi, Gourab and Motamarri, Phani and Rogers, David and Zimmerman, Paul and Gavini, Vikram},
  title     = {Large-Scale Materials Modeling at Quantum Accuracy: Ab Initio Simulations of Quasicrystals and Interacting Extended Defects in Metallic Alloys},
  booktitle = {Proceedings of the International Conference for High Performance Computing, Networking, Storage and Analysis},
  series    = {SC '23},
  publisher = {Association for Computing Machinery},
  address   = {New York, NY, USA},
  year      = {2023},
  doi       = {10.1145/3581784.3627037},
  note      = {ACM Gordon Bell Prize 2023}
}

@article{Zhou2006,
  author  = {Zhou, Yunkai and Saad, Yousef and Tiago, Murilo L. and Chelikowsky, James R.},
  title   = {Self-consistent-field calculations using {C}hebyshev-filtered subspace iteration},
  journal = {Journal of Computational Physics},
  volume  = {219},
  number  = {1},
  pages   = {172--184},
  year    = {2006},
  doi     = {10.1016/j.jcp.2006.03.017}
}

@inproceedings{austin2024roofline,
  author    = {Austin, Brian and Kulkarni, Dhruva and Cook, Brandon and Williams, Samuel and Wright, Nicholas J.},
  title     = {System-Wide Roofline Profiling -- a Case Study on {NERSC}'s {Perlmutter} Supercomputer},
  booktitle = {SC24-W: Workshops of the International Conference for High Performance Computing, Networking, Storage and Analysis},
  year      = {2024},
  publisher = {IEEE}
}

@misc{cankur2025characterizing,
  author        = {Cankur, Onur and Austin, Brian and Kulkarni, Dhruva and Bhatele, Abhinav},
  title         = {Characterizing Production {GPU} Workloads using System-wide Telemetry Data},
  year          = {2026},
  eprint        = {2502.18680},
  archivePrefix = {arXiv},
  primaryClass  = {cs.DC},
  note          = {arXiv v2, 24 Feb 2026}
}

@inproceedings{antici2024mcbound,
  author    = {Antici, Francesco and Bartolini, Andrea and Kiziltan, Zeynep and Babaoglu, Ozalp and Kodama, Yuetsu},
  title     = {{MCBound}: An Online Framework to Characterize and Classify Memory/Compute-bound {HPC} Jobs},
  booktitle = {SC24: International Conference for High Performance Computing, Networking, Storage and Analysis},
  year      = {2024},
  publisher = {IEEE},
  doi       = {10.1109/SC41406.2024.00062}
}

@inproceedings{frontier,
author = {Atchley, Scott and Zimmer, Christopher and Lange, John and Bernholdt, David and Melesse Vergara, Veronica and Beck, Thomas and Brim, Michael and Budiardja, Reuben and Chandrasekaran, Sunita and Eisenbach, Markus and Evans, Thomas and Ezell, Matthew and Frontiere, Nicholas and Georgiadou, Antigoni and Glenski, Joe and Grete, Philipp and Hamilton, Steven and Holmen, John and Huebl, Axel and Jacobson, Daniel and Joubert, Wayne and Mcmahon, Kim and Merzari, Elia and Moore, Stan and Myers, Andrew and Nichols, Stephen and Oral, Sarp and Papatheodore, Thomas and Perez, Danny and Rogers, David M. and Schneider, Evan and Vay, Jean-Luc and Yeung, P. K.},
title = {Frontier: Exploring Exascale},
year = {2023},
isbn = {9798400701092},
publisher = {Association for Computing Machinery},
address = {New York, NY, USA},
url = {https://doi.org/10.1145/3581784.3607089},
doi = {10.1145/3581784.3607089},
booktitle = {Proceedings of the International Conference for High Performance Computing, Networking, Storage and Analysis},
articleno = {52},
numpages = {16},
location = {Denver, CO, USA},
series = {SC '23}
}

@inproceedings{cao2021leveraging
,title={Leveraging parsec runtime support to tackle challenging 3d data-sparse matrix problems}
,author={Cao, Qinglei and Pei, Yu and Akbudak, Kadir and Bosilca, George and Ltaief, Hatem and Keyes, David and Dongarra, Jack}
,booktitle={2021 IEEE International Parallel and Distributed Processing Symposium (IPDPS)}
,pages={79--89}
,year=2021
,organization={IEEE}
,doi={10.1109/IPDPS49936.2021.00017}
}

@article{demmel2026blasgrade
,author={Demmel, James and Henry, Greg and Kozachenko, Igor and Langou, Julien and Li, Xiaoye Sherry and Riedy, Jason and Vanover, Jackson}
,title={How to grade the accuracy of the BLAS}
,journal={arXiv e-prints}
,year=2026
,month=sep
,eid={arXiv:2609.12307}
,pages={arXiv:2609.12307}
,doi={10.48550/arXiv.2609.12307}
,archivePrefix={arXiv}
,eprint={2609.12307}
,primaryClass = {cs.NA}
}

@inproceedings{luszczek2025factozk
,author={Piotr Luszczek and Vijay Gadepally and Latoya Anderson and William Arcand and David Bestor and William Bergeron and Alexander Bonn and Daniel J.  Burrill and Chansup Byun and Michael Houle and Matthew Hubbell and Michael Jones and Peter Michaleas and Guillermo Morales and Julia Mullen and Andrew Prout and Albert Reuther and Alebrto Rosa and Charles Yee and Jeremy Kepner}
,title={Performance and Numerical Aspects of Decompositional Factorizations with {FP64} Floating-Point Emulation in {INT8}}
,year=2025
,booktitle={IEEE High Performance Extreme Computing Conference (HPEC)}
,pages={1-7}
,doi={10.1109/HPEC67600.2025.11196192}
}

@article{demmelStabilityBlockAlgorithms1992
,title={Stability of Block Algorithms with Fast Level-3 {{BLAS}}}
,author={Demmel, James W. and Higham, Nicholas J.}
,year=1992
,month=sep
,journal={ACM Trans. Math. Softw.}
,volume=18
,number=3
,pages={274--291}
,issn={0098-3500}
,doi={10.1145/131766.131769}
,urldate={2024-08-17}
}

@article{demmelStabilityBlockLU1995
,title={Stability of Block {{LU}} Factorization}
,author={Demmel, James W. and Higham, Nicholas J. and Schreiber, Robert S.}
,year=1995
,month=mar
,journal={Numerical Linear Algebra with Applications}
,volume=2
,number=2
,pages={173--190}
,issn={1099-1506}
,doi={10.1002/nla.1680020208}
,urldate={2023-01-18}
,langid={english}
}

@article{dongarra2003hpl
,author={Jack J. Dongarra and Piotr Luszczek and Antoine Petitet}
,title={The {LINPACK} Benchmark: Past, Present, and Future}
,journal={Concurrency and Computation: Practice and Experience}
,volume=15
,number=9
,pages={803-820}
,month={August 10}
,year=2003
,doi={10.1002/cpe.728}
}

@article{dongarra2026hplmxp
,author={Jack Dongarra and Piotr Luszczek}
,title={{HPL-MxP} {Benchmark:} Mixed-precision algorithms, iterative refinement, and scalable data generation}
,journal={The International Journal of High Performance Computing Applications}
,volume=40
,number=1
,pages={52-62}
,year=2026
,month=jan
,url={https://journals.sagepub.com/doi/abs/10.1177/10943420251382476}
,doi={10.1177/10943420251382476}
}

@book{wilkinsonRoundingErrorsAlgebraic1963
,title={Rounding Errors in Algebraic Processes}
,author={Wilkinson, James H.}
,year=1963
,publisher={{Prentice-Hall}}
,address={{Princeton, NJ, USA}}
,isbn={0-486-67999-3}
}

@book{wilkinsonAlgebraicEigenvalueProblem1965
,title={The Algebraic Eigenvalue Problem}
,author={Wilkinson, James H.}
,year=1965
,publisher={{Oxford University Press}}
,address={{London, UK}}
,isbn={978-0-19-853418-1}
}

@article{turing1948rounderrmtx
,title={Rounding-off Errors in Matrix Processes}
,author={Turing, Alan M.}
,year=1948
,month=jan
,journal={The Quarterly Journal of Mechanics and Applied Mathematics}
,volume=1
,number=1
,pages={287--308}
,issn={0033-5614}
,doi={10.1093/qjmam/1.1.287}
,urldate = {2021-10-01}
}

\end{document}